\documentclass[11pt,a4paper,reqno,twoside]{amsart}

\usepackage{amssymb,mathtools}
\usepackage{array,enumitem}
\usepackage[round,authoryear]{natbib}
\usepackage[hidelinks]{hyperref}
\usepackage{cleveref}

\theoremstyle{definition}
\newtheorem{definition}{Definition}[section]
\newtheorem{setting}[definition]{Setting}
\newtheorem{remark}[definition]{Remark}
\newtheorem{note}[definition]{Note}
\newtheorem{fact}[definition]{Fact}

\theoremstyle{plain}
\newtheorem{proposition}[definition]{Proposition}
\newtheorem{lemma}[definition]{Lemma}
\newtheorem{corollary}[definition]{Corollary}
\newtheorem{maintheorem}{Theorem}

\newcommand{\qvfrefalias}[1]{%
  \AddToHook{env/#1/begin}{\crefalias{definition}{#1}}}
\qvfrefalias{setting}
\qvfrefalias{remark}
\qvfrefalias{note}
\qvfrefalias{fact}
\qvfrefalias{proposition}
\qvfrefalias{lemma}
\qvfrefalias{corollary}

\crefname{section}{Section}{Sections}
\crefname{definition}{Definition}{Definitions}
\crefname{setting}{Setting}{Settings}
\crefname{remark}{Remark}{Remarks}
\crefname{note}{Note}{Notes}
\crefname{fact}{Fact}{Facts}
\crefname{proposition}{Proposition}{Propositions}
\crefname{lemma}{Lemma}{Lemmas}
\crefname{corollary}{Corollary}{Corollaries}

\newcommand{\R}{\mathbb{R}}
\newcommand{\Z}{\mathbb{Z}}
\newcommand{\dd}{\,d}
\newcommand{\term}[1]{\textbf{\textup{#1}}}

\AtBeginDocument{\let\qvftablelabel\label}
\newcommand{\qvftableheading}[2]{%
  \mbox{\normalfont\refstepcounter{table}\qvftablelabel{#1}%
    \tablename~\thetable\enspace #2}}
\newcommand{\qvfcell}[1]{%
  \vcenter{\kern5pt\hbox{\(\displaystyle #1\)}\kern5pt}}

\title[Legendre duality for simple quadratic NEFs]{Legendre duality for simple quadratic natural exponential families}
\author{Keiji Yahata}
\address{Graduate School of Mathematical Sciences, The University of Tokyo, Tokyo 153-8914, Japan}
\email{kyahata@ms.u-tokyo.ac.jp}
\subjclass[2020]{Primary 62H05; Secondary 44A10, 62E10}
\keywords{Natural exponential family, quadratic variance function, J{\o}rgensen set, Legendre transform, Laplace transform, negative multinomial distribution}

\makeatletter
\hypersetup{
  pdftitle={\@title},
  pdfauthor={\authors},
  pdfkeywords={\@keywords},
  pdfsubject={Mathematics Subject Classification (2020): \@subjclass}
}
\makeatother

\begin{document}
\begin{abstract}
For a natural exponential family with log-partition function \(\kappa\), the J{\o}rgensen set consists of all \(r>0\) for which \(r\kappa\) is the log-Laplace transform of a positive measure.
Replacing \(\kappa\) by its Legendre transform \(\kappa^\vee\) yields a dual analogue of the J{\o}rgensen set.
We determine this set for the standard base measure of each type in Casalis's classification of simple quadratic natural exponential families.
In dimension \(d\), this set is empty for the hyperbolic type, whereas for every negative multinomial-gamma type it consists of all \(r>0\) satisfying \(r\geq(d-1)/2\).
For the Poisson--Gaussian and multinomial types, every \(r>0\) is admissible.
\end{abstract}
\maketitle
\setcounter{tocdepth}{1}
\tableofcontents

\section{Introduction}
\label{sec:qvf-introduction}
If a function is the log-Laplace transform of a positive measure on \(\R^d\), is the same true of its Legendre transform?
This question arises naturally in the study of duality for natural exponential families (NEFs, see \citealp[\S~2]{Morris1982}).
Indeed, for the NEF generated by a positive measure \(\mu\) on \(\R^d\), the log-partition function \(k_\mu\) and its Legendre transform \(k_\mu^\vee\) are potentials for the Fisher metric in canonical and mean coordinates, respectively \citep{Amari2016,Shima2007}.

\citet{Letac2022} studied this question for various NEFs and found counterexamples even among simple quadratic NEFs.
\citet{Morris1982} classified the one-dimensional NEFs whose variance functions are polynomials of degree at most two, and \citet{Casalis1996} classified the multivariate simple quadratic NEFs.

What happens if we allow positive multiples of \(k_\mu^\vee\)?
The set of all \(r>0\) for which \(rk_\mu\) is the log-Laplace transform of a positive measure is called the J{\o}rgensen set of \(\mu\) \citep{Jorgensen1987,CasalisLetac1994}.
By analogy, we consider the set of all \(r>0\) for which \(rk_\mu^\vee\) is the log-Laplace transform of a positive measure.

In dimension \(d=1\), this set is either \(\R_{>0}\) or \(\varnothing\) for the standard base measure (\cref{def:qvf-standard-base-measure}) of each type of simple quadratic NEF \citep{Letac2022,Yahata2026}.
Table~\ref{tab:qvf-known-results} summarizes the known results for \(d\geq2\) (for the J{\o}rgensen sets, see \citealp{Casalis1996,Letac1989,Letac1992}).
We follow \citet[\S~2.2]{Casalis1996} in our notation for the types.
The entry ``unknown'' means that, to the best of the author's knowledge, the full range of \(r\) had not been determined in the literature.

\par\noindent\begin{minipage}{\linewidth}
\[
\begin{array}{c|c|c}
\multicolumn{3}{c}{\qvftableheading{tab:qvf-known-results}{Known results for simple quadratic NEFs (\(d\geq2\))}}\\[5pt]
\text{type} & rk_\mu & rk_\mu^\vee \\
\hline
(PG)_k\ (0\leq k\leq d) & \R_{>0} & \R_{>0}\enspace\text{(a)} \\
M & \Z_{>0} & \R_{>0}\enspace\text{(b)} \\
H & \R_{>0} & \text{unknown}\enspace\text{(c)} \\
(NM\text{-}ga)_0 & \R_{>0} & \left[\dfrac{d-1}{2},\infty\right)\enspace\text{(d)} \\
(NM\text{-}ga)_k\ (1\leq k\leq d) & \R_{>0} & \text{unknown}
\end{array}
\]
\begin{description}[font=\normalfont,leftmargin=2.6em,labelwidth=2em,labelsep=.6em,nosep]
\item[(a)] \citet[\S\S~4.3, 7.3]{Letac2022}.
\item[(b)] \citet[\S\S~4.3, 7.2 (Lemma~1)]{Letac2022}.
\item[(c)] \citet[\S~7.3]{Letac2022} ruled out \(r=1\).
\item[(d)] \citet[Proposition~4.2]{CasalisLetac1994}.
\end{description}
\end{minipage}\par\medskip

In this paper, we determine the range of \(r\) in the last column for the remaining types in Table~\ref{tab:qvf-known-results}, namely \(H\) and \((NM\text{-}ga)_k\) for \(1\leq k\leq d\).

\newcommand{\qvfclassificationtitle}{Range of \(r\) for each standard base measure}
\newcommand{\qvfclassificationheading}{\qvftableheading}
\begin{maintheorem}
For each type of simple quadratic NEFs on \(\R^d\) and its standard base measure \(\mu\),
the sets of \(r>0\) for which \(rk_\mu\) and \(rk_\mu^\vee\), respectively, are log-Laplace transforms of positive measures on \(\R^d\) are given below.
\[
\begin{array}{c|c|c}
\multicolumn{3}{c}{\qvfclassificationheading{tab:qvf-classification}{\qvfclassificationtitle}}\\[5pt]
\text{type} & rk_\mu & rk_\mu^\vee \\
\hline
(PG)_k\ (0\leq k\leq d) & \R_{>0} & \R_{>0} \\
M & \Z_{>0} & \R_{>0} \\
H & \R_{>0} & \varnothing \\
(NM\text{-}ga)_k\ (0\leq k\leq d) & \R_{>0} & \left[\dfrac{d-1}{2},\infty\right)\cap\R_{>0}
\end{array}
\]
\end{maintheorem}
\renewcommand{\qvfclassificationheading}[2]{%
  \mbox{\normalfont\tablename~\ref{#1} (repeated)\enspace #2}}

For type \(H\), we use a result of \citet{Yahata2026} to show that \(rk_\mu^\vee\) is not the log-Laplace transform of a positive measure for any \(r>0\).

For the \((NM\text{-}ga)_k\) types with \(d\geq2\), we show that the threshold \((d-1)/2\), previously known for \(k=0\), applies to all \(k\).

Section~\ref{sec:qvf-dual-measures} introduces the notation and states the main theorem.
We establish auxiliary results in Sections~\ref{sec:qvf-laplace-operations}--\ref{sec:qvf-building-blocks} and prove the theorem in Sections~\ref{sec:qvf-pg-m-h}--\ref{sec:qvf-nm-k-equals-d}.

\section{Preliminaries}
\label{sec:qvf-dual-measures}

We first fix notation for measures and their Laplace transforms and review the operations on measures that underlie the closure properties in Section~\ref{sec:qvf-laplace-operations}.
We then introduce the sets \(J(\mu)\) and \(J^\vee(\mu)\) associated with a natural exponential family (\cref{def:qvf-jorgensen-set}) and state the main theorem in terms of Casalis's classification (\cref{fact:qvf-casalis}).

\subsection{Measures and Laplace transforms}
\label{subsec:qvf-measures}

Throughout, we equip each topological space with its Borel \(\sigma\)-algebra.
By a positive measure we mean a nonzero nonnegative measure.
We extend any measure on a subset to the ambient space by zero.

For \(m\in(\R_{\geq 0})^d\), we write \(|m|:=\sum_{i=1}^d m_i\).

\begin{definition}[{\citet[p.~55]{Kallenberg2021}}]
\label{def:qvf-measurable-family}
Let \(\Omega,X\) be measurable spaces and \((\mu_t)_{t\in \Omega}\) be a family of nonnegative measures on \(X\).
Set \(K(t,B):=\mu_t(B)\).
We call \(K\colon\Omega\to X\) a \term{kernel} if the map \(t\mapsto\mu_t(B)\) is a measurable function for every measurable subset \(B\) of \(X\).
We also write \((\mu_t)_{t\in\Omega}\) for \(K\).
\end{definition}

In particular, when each \(\mu_t\) is a probability measure,
the kernel \(K\) is a Markov kernel.

\begin{definition}[{Operations on nonnegative measures}]
\label{def:qvf-measure-operations}
Let \(E,E'\) be finite-dimensional real vector spaces, \(\lambda,\nu\) be nonnegative measures on \(E\), and \(\rho\) be a nonnegative measure on \(E'\).
\begin{enumerate}[label=\textup{(\roman*)},ref={(\roman*)},labelsep=0.5em,leftmargin=*,widest={\vbox{\hbox{\romannumeral1}\hbox{\romannumeral2}\hbox{\romannumeral3}\hbox{\romannumeral4}\hbox{\romannumeral5}\hbox{\romannumeral6}}}]
\item
Define the nonnegative linear combination \(a\lambda+b\nu\) by requiring that, for all \(a,b\ge0\),
\[
  (a\lambda+b\nu)(B):=a\lambda(B)+b\nu(B)\qquad(B\in\mathcal B(E)).
\]
\item
Define the product measure \(\lambda\otimes\rho\) by requiring that, for all \(\sigma\)-finite measures \(\lambda,\rho\),
\[
  (\lambda\otimes\rho)(B\times C):=\lambda(B)\rho(C)
  \qquad(B\in\mathcal B(E),\ C\in\mathcal B(E')).
\]
\item
Define the convolution \(\lambda*\nu\) by requiring that, for all \(\sigma\)-finite measures \(\lambda,\nu\),
\[
  \lambda*\nu:=(+)_\#(\lambda\otimes\nu)
  \qquad(+\colon E\times E\to E,\ (x,y)\mapsto x+y).
\]
\item
Define the weighted measure \(h\lambda\) by requiring that, for every measurable function \(h\colon E\to[0,\infty]\),
\[
  (h\lambda)(B):=\int_B h(z)\,\dd\lambda(z)\qquad(B\in\mathcal B(E)).
\]
\item
Let \(X\) be a measurable space, \(\alpha\) be a nonnegative measure on \(X\), and \(S\colon X\to E\) be a measurable map.
Define the pushforward \(S_\#\alpha\) by
\[
  (S_\#\alpha)(C):=\alpha(S^{-1}(C))\qquad(C\in\mathcal B(E)).
\]
\item\label{itm:qvf-measure-mixture}
Let \(\Omega,X\) be measurable spaces, \(\alpha\) be a nonnegative measure on \(\Omega\), and \((\mu_t)_{t\in\Omega}\colon\Omega\to X\) be a kernel.
Define the mixture \(\mu=\int_{\Omega}\mu_t\dd\alpha(t)\) of \((\mu_t)_{t\in\Omega}\) by requiring that, for every measurable subset \(B\) of \(X\),
\[
  \mu(B):=\int_{\Omega}\mu_t(B)\dd\alpha(t).
\]
\end{enumerate}
\end{definition}

\begin{fact}[{\citet[Lemma~3.3(v), pp.~58--59]{Kallenberg2021}}]
\label{prop:qvf-mix}
The mixture \(\mu\) of \cref{def:qvf-measure-operations}~\ref{itm:qvf-measure-mixture} is a nonnegative measure on \(X\).
Also, for every measurable function \(h\colon X\to[0,+\infty]\),
\[
\int_X h\,\dd\mu
  =\int_{\Omega}\left(\int_X h\,\dd\mu_t\right)\dd\alpha(t)\in[0,+\infty].
\]
\end{fact}

\begin{definition}
\label{def:qvf-log-laplace-transform}
Let \(E\) be a finite-dimensional real vector space.
\begin{enumerate}[label=\textup{(\roman*)},ref={(\roman*)},labelsep=0.5em,leftmargin=*,widest={\vbox{\hbox{\romannumeral1}\hbox{\romannumeral2}}}]
\item
Let \(\lambda\) be a nonnegative measure on \(E\).
Define the \term{Laplace transform} \(L_\lambda\) of \(\lambda\) by
\[
  L_\lambda\colon E^\vee\to[0,\infty],\qquad
  \xi\mapsto\int_E e^{\langle\xi,x\rangle}\dd\lambda(x).
\]
Define \(\operatorname{dom}L_\lambda\) by
\[
  \operatorname{dom}L_\lambda:=\{\xi\in E^\vee\mid L_\lambda(\xi)<\infty\}.
\]
We also write \(L_\lambda\) for \(L_\lambda\vert_{\operatorname{dom}L_\lambda}\colon\operatorname{dom}L_\lambda\to\R_{\ge0}\).
\item
Let \(\lambda\) be a positive measure on \(E\).
Note that \(L_\lambda>0\) on \(E^\vee\).
Define the \term{log-Laplace transform} \(\ell_\lambda\) of \(\lambda\) by
\[
  \ell_\lambda\colon E^\vee\to(-\infty,\infty],\qquad
  \xi\mapsto\log L_\lambda(\xi).
\]
Define \(\operatorname{dom}\ell_\lambda\) by
\[
  \operatorname{dom}\ell_\lambda:=\{\xi\in E^\vee\mid\ell_\lambda(\xi)<\infty\}
    =\operatorname{dom}L_\lambda.
\]
We also write \(\ell_\lambda\) for \(\ell_\lambda\vert_{\operatorname{dom}\ell_\lambda}\colon\operatorname{dom}\ell_\lambda\to\R\).
\end{enumerate}
\end{definition}

\begin{note}
\label{note:qvf-laplace-sigma-finite}
Let \(E\) be a finite-dimensional real vector space and \(\mu\) be a nonnegative measure on \(E\).
We have
\[
  \operatorname{dom}L_\mu\ne\varnothing\quad\implies\quad
\mu\text{ is }\sigma\text{-finite}.
\]
\end{note}

\begin{fact}[{\citet[\S~7.1, Theorem~7.1, p.~103 and Theorem~7.2, p.~105]{BarndorffNielsen2014}}]
\label{fact:qvf-log-laplace-convexity}
Let \(E\) be a finite-dimensional real vector space, \(\mu\) be a \(\sigma\)-finite positive measure on \(E\), and \(D:=\operatorname{Int}\operatorname{dom}L_\mu\).
If \(\operatorname{dom}L_\mu\ne\varnothing\),
the following hold.
\begin{enumerate}[label=\textup{(\roman*)},ref={(\roman*)},labelsep=0.5em,leftmargin=*,widest={\vbox{\hbox{\romannumeral1}\hbox{\romannumeral2}\hbox{\romannumeral3}}}]
\item\label{itm:qvf-log-laplace-convex}
The function \(E^\vee\to\R\cup\{+\infty\},\ \xi\mapsto\log\int_E e^{\langle\xi,x\rangle}\dd\mu(x)\) is closed and convex.
In particular, each of \(\operatorname{dom}L_\mu\) and \(\operatorname{Int}\operatorname{dom}L_\mu\) is convex.
\item\label{itm:qvf-fourier-laplace}
If \(D\ne\varnothing\),
the function \(L_\mu(z):=\int_E e^{\langle z,x\rangle}\,\dd\mu(x)\) is holomorphic on \(D+iE^\vee\).
\item\label{itm:qvf-laplace-differentiation}
Let \(z\in D+iE^\vee,\ m\ge1,\ v_1,\ldots,v_m\in E^\vee\).
We have
\[
  \partial_{v_1}\cdots\partial_{v_m}L_\mu(z)
  =\int_E\Bigl(\prod_{j=1}^m\langle v_j,x\rangle\Bigr)e^{\langle z,x\rangle}\,\dd\mu(x).
\]
\end{enumerate}
\end{fact}

\begin{note}
\label{note:qvf-products-convolution}
Let \(E,E'\) be finite-dimensional real vector spaces, \(\mu,\nu\) be \(\sigma\)-finite positive measures on \(E\), and \(\rho\) be a \(\sigma\)-finite positive measure on \(E'\).
The following hold.
\begin{enumerate}[label=\textup{(\roman*)},ref={(\roman*)},labelsep=0.5em,leftmargin=*,widest={\vbox{\hbox{\romannumeral1}\hbox{\romannumeral2}\hbox{\romannumeral3}\hbox{\romannumeral4}\hbox{\romannumeral5}}}]
\item\label{itm:qvf-positive-combination-formula}
Let \(a,b>0\).
Then
\[
  \begin{aligned}
    \operatorname{dom}L_{a\mu+b\nu}&=\operatorname{dom}L_\mu\cap\operatorname{dom}L_\nu,\\
    L_{a\mu+b\nu}(\xi)&=aL_\mu(\xi)+bL_\nu(\xi) &&(\xi\in\operatorname{dom}L_{a\mu+b\nu}).
  \end{aligned}
\]
\item\label{itm:qvf-product-measure-formula}
\[
  \begin{aligned}
    \operatorname{dom}L_{\mu\otimes\rho}&=\operatorname{dom}L_\mu\times\operatorname{dom}L_\rho,\\
    L_{\mu\otimes\rho}(\xi,\eta)&=L_\mu(\xi)L_\rho(\eta) &&((\xi,\eta)\in\operatorname{dom}L_{\mu\otimes\rho}).
  \end{aligned}
\]
\item\label{itm:qvf-convolution-formula}
\[
  \begin{aligned}
    \operatorname{dom}L_{\mu*\nu}&=\operatorname{dom}L_\mu\cap\operatorname{dom}L_\nu,\\
    L_{\mu*\nu}(\xi)&=L_\mu(\xi)L_\nu(\xi) &&(\xi\in\operatorname{dom}L_{\mu*\nu}).
  \end{aligned}
\]
\item\label{itm:qvf-exponential-tilt-formula}
For every \(\xi_0\in E^\vee\),
set \(\lambda:=e^{\langle\xi_0,\cdot\rangle}\mu\).
We have
\[
  \begin{aligned}
    \operatorname{dom}L_\lambda&=\operatorname{dom}L_\mu-\xi_0,\\
    L_\lambda(\xi)&=L_\mu(\xi+\xi_0) &&(\xi\in\operatorname{dom}L_\lambda).
  \end{aligned}
\]
\item\label{itm:qvf-affine-pushforward-formula}
For every \(A\in\operatorname{Lin}(E,E'),\ b\in E'\),
set \(T(z):=Az+b\).
We have
\[
  \begin{aligned}
    \operatorname{dom}L_{T_\#\mu}&=(A^\vee)^{-1}(\operatorname{dom}L_\mu),\\
    L_{T_\#\mu}(\xi)&=e^{\langle\xi,b\rangle}L_\mu(A^\vee\xi)
      &&(\xi\in\operatorname{dom}L_{T_\#\mu}).
  \end{aligned}
\]
\end{enumerate}
\end{note}

\begin{note}
\label{note:qvf-laplace-uniqueness}
Let \(E\) be a finite-dimensional real vector space, \(\mu,\nu\) be nonnegative measures on \(E^\vee\), and \(\varnothing\ne D\subset\operatorname{dom}L_\mu\cap\operatorname{dom}L_\nu\) be an open set.
Applying \cref{fact:qvf-glockner} to an open ball in \(D\),
we have
\[
  L_\mu\vert_D=L_\nu\vert_D\implies\mu=\nu.
\]
\end{note}

\subsection{Natural exponential families}

We write \(A\succ0\) if the symmetric bilinear form \(A\) is positive definite.
We write \(A\succeq0\) if \(A\) is positive semidefinite.

\begin{definition}[{\citet[\S~26, p.~256]{Rockafellar1970}}]
\label{def:qvf-legendre}
Let \(E\) be a finite-dimensional real vector space and \(\varnothing\ne D\subset E\) be an open convex set.
Let \(f\in C^\infty(D)\) and \(\nabla\) be the restriction to \(D\) of the standard affine connection on \(E\).
Assume that
\[
  \nabla^2 f(x)\succ0\qquad(x\in D).
\]
Note that \(\nabla f\colon D\to\nabla f(D)\subset E^\vee\) is a diffeomorphism.
Define the \term{Legendre transform} \(f^\vee\) of \(f\) by
\[
  f^\vee\colon\nabla f(D)\to\R,\qquad
  f^\vee(y):=\langle y,x\rangle-f(x)
  \quad\bigl(x=(\nabla f)^{-1}(y)\bigr).
\]
\end{definition}

\begin{definition}[{\citet[\S1, pp.~1828--1829]{Casalis1996}}]
\label{def:qvf-nef-notation}
Let \(E\) be a finite-dimensional real vector space and \(\mu\) be a positive measure on \(E\).
For each \(S\subset E\),
let \(\operatorname{aff}(S)\) denote the affine hull of \(S\).
Let \(\nabla\) and \(\nabla^\vee\) denote the standard affine connections on \(E^\vee\) and \(E\), respectively.
Define the set \(\Theta_\mu\) by
\[
  \Theta_\mu:=\operatorname{Int}\operatorname{dom}\ell_\mu\subset E^\vee.
\]
Assume \(\Theta_\mu\ne\varnothing\) and \(\operatorname{aff}(\operatorname{supp}\mu)=E\).
\begin{enumerate}[label=\textup{(\roman*)},ref={(\roman*)},labelsep=0.5em,leftmargin=*,widest={\vbox{\hbox{\romannumeral1}\hbox{\romannumeral2}\hbox{\romannumeral3}}}]
\item\label{itm:qvf-open-nef}
We call \(k_\mu:=\ell_\mu\big|_{\Theta_\mu}\) the \term{log-partition function}.
Define the \term{open NEF} \(F(\mu)\) generated by \(\mu\) by
\[
  \begin{aligned}
    &F(\mu):=\{\mu_\theta\mid\theta\in\Theta_\mu\},\\
    &\quad\text{where}\enspace
      \dd\mu_\theta(x):=e^{\langle\theta,x\rangle-k_\mu(\theta)}\,\dd\mu(x)
      \qquad(x\in E).
  \end{aligned}
\]
Here, each \(\mu_\theta\) is a probability measure on \(E\).
We call \(\mu\) a \term{base measure} of \(F(\mu)\) and \(\Theta_\mu\) the \term{canonical parameter space} of \(F(\mu)\).
\item
Define the \term{mean parameter space} \(M_{F(\mu)}\) of \(F(\mu)\) by
\[
  M_{F(\mu)}:=\nabla k_\mu(\Theta_\mu)\subset E.
\]
Let \(k_\mu^\vee\colon M_{F(\mu)}\to\R\) denote the Legendre transform of \(k_\mu\).
\item\label{itm:qvf-variance-function}
Define the \term{variance function} \(V_{F(\mu)}\) of \(F(\mu)\) by
\[
  V_{F(\mu)}\colon M_{F(\mu)}\longrightarrow\operatorname{Sym}^2(E),\qquad
  V_{F(\mu)}(m):=\nabla^2 k_\mu\bigl((\nabla k_\mu)^{-1}(m)\bigr).
\]
\end{enumerate}
\end{definition}

\begin{remark}
\label{rem:qvf-dual-hessian-structures}
Assume \(\Theta_\mu\ne\varnothing,\ \operatorname{aff}(\operatorname{supp}\mu)=E\).
Then
\[
  k_\mu\in C^\omega(\Theta_\mu),\qquad
  \nabla^2 k_\mu(\theta)\succ0\quad(\theta\in\Theta_\mu).
\]
By abuse of notation, we write \(\nabla\) and \(\nabla^\vee\) for \(\nabla|_{\Theta_\mu}\) and \(\nabla^\vee|_{M_{F(\mu)}}\), respectively.
The following two Hessian manifolds are mutually dual.
\[
  (\Theta_\mu,\nabla,\nabla^2 k_\mu)
  \overset{\nabla k_\mu}{\underset{\nabla^\vee k_\mu^\vee}{\rightleftarrows}}
  (M_{F(\mu)},\nabla^\vee,(\nabla^\vee)^2 k_\mu^\vee).
\]
\end{remark}

\subsection{Simple quadratic NEFs and the main theorem}

\begin{note}[{\citet[p.~129]{Jorgensen1987}; \citet[p.~146]{CasalisLetac1994}}]
\label{note:qvf-convolution-powers}
Let \(E\) be a finite-dimensional real vector space.
Let \(\mu\) be a positive measure on \(E\) satisfying \(\Theta_\mu\neq\varnothing\).
Let \(r>0\).
We call the positive measure \(\eta\) on \(E\) the \term{convolution power} of \(\mu\) of order \(r\) and denote it by \(\mu^{*r}\) if
\[
\Theta_\eta=\Theta_\mu,\qquad
  \ell_\eta=r\ell_\mu\quad\text{on }\Theta_\mu.
\]
\end{note}

\begin{definition}
\label{def:qvf-jorgensen-set}
\label{def:qvf-dual-parameter-set}
Let \(E\) be a finite-dimensional real vector space and \(\mu\) be a base measure of an open NEF on \(E\).
Define sets \(J(\mu),J^\vee(\mu)\) by
\[
\begin{aligned}
  J(\mu)&:=\left\{r\in\R_{>0}\,\middle|\,
\begin{array}{@{}l@{}}
\text{for some positive measure \(\eta\) on \(E\)}\\
\Theta_\mu\subset\operatorname{dom}\ell_\eta,\quad \ell_\eta=rk_\mu\ \text{on }\Theta_\mu
\end{array}
  \right\},\\[3pt]
  J^\vee(\mu)&:=\left\{r\in\R_{>0}\,\middle|\,
\begin{array}{@{}l@{}}
\text{for some positive measure \(\rho\) on \(E^\vee\)}\\
M_{F(\mu)}\subset\operatorname{dom}\ell_\rho,\quad \ell_\rho=rk_\mu^\vee\ \text{on }M_{F(\mu)}
\end{array}
  \right\}.
\end{aligned}
\]
We call \(J(\mu)\) the \term{J\o rgensen set} of \(\mu\).
\end{definition}

\begin{note}[{Convolution powers and the J{\o}rgensen set}]
\label{note:qvf-convolution-power-domain}
The set \(J(\mu)\) consists of all \(r>0\) for which the convolution power \(\mu^{*r}\) exists.
Indeed, let \(r\in J(\mu)\).
Let \(\eta\) be a positive measure on \(E\) satisfying \(\ell_\eta=rk_\mu\ \text{on }\Theta_\mu\).
Since \(\Theta_\mu\subset\Theta_\eta\) and \((L_\eta)^{1/r}\vert_{\Theta_\eta}\) is a real analytic extension of \(L_\mu\vert_{\Theta_\mu}\),
by \cref{fact:qvf-laplace-maximality},
\(\Theta_\eta=\Theta_\mu\) holds.
The converse follows immediately from the definition.
\end{note}

Let \(F\) be an open NEF on \(\R^d\).
Following \citet[(1.3), p.~1829]{Casalis1996},
we call \(F\) a \term{simple quadratic NEF} if
\[
  \begin{aligned}
    &V_F(m)=a\,m\,{}^t m+B(m)+C\qquad(m\in M_F),\\
    &\quad\text{where}\enspace a\in\R,\quad
      B\in\operatorname{Lin}(\R^d,\operatorname{Sym}_d(\R)),\quad C\in\operatorname{Sym}_d(\R).
  \end{aligned}
\]

\begin{fact}[{\citet[\S\S~2.1--2.2, Theorem~2.1]{Casalis1996}}]
\label{fact:qvf-casalis}
\begin{enumerate}[label=\textup{(\roman*)},ref={(\roman*)},labelsep=0.5em,leftmargin=*,widest={\vbox{\hbox{\romannumeral1}\hbox{\romannumeral2}}}]
\item\label{itm:qvf-casalis-type}
Let \(F=F(\mu)\) be an open NEF on \(\R^d\), \(T\colon\R^d\to\R^d,\ T(x)=Ax+b\) be an affine isomorphism, and \(p\in J(\mu)\).
Set \(T_\#F:=\{T_\#P\mid P\in F\}\) and \(F_p:=F(\mu^{*p})\).
We have
\[
  \begin{aligned}
    M_{T_\#F}&=T(M_F),& V_{T_\#F}(m)&=A V_F(T^{-1}m)\,{}^t A,\\
    M_{F_p}&=pM_F,& V_{F_p}(m)&=pV_F(m/p).
  \end{aligned}
\]
Let \(F'\) be an open NEF on \(\R^d\).
We say that the open NEFs \(F,F'\) are \term{of the same type} if
there exist a positive number \(p\in J(\mu)\) and an affine isomorphism \(T\) such that
\(F_p=T_\# F'\).
\item\label{itm:qvf-casalis-classification}
Let \(F\) be a simple quadratic NEF on \(\R^d\).
The type of \(F\) is one of the following \(2d+4\) types.
\begin{enumerate}[label=\textup{(\alph*)},ref={(\alph*)},labelsep=0.5em,leftmargin=*,widest={\vbox{\hbox{a}\hbox{b}\hbox{c}\hbox{d}}}]
\item \((PG)_k\) (Poisson--Gaussian), \(0\le k\le d\) (\cref{set:qvf-pg})
\item \(M\) (multinomial) (\cref{set:qvf-m})
\item \(H\) (hyperbolic) (\cref{set:qvf-h})
\item \((NM\text{-}ga)_k\) (negative multinomial-gamma), \(0\le k\le d\) (\cref{set:qvf-nm-k-less-than-d,set:qvf-nm-k-equals-d})
\end{enumerate}
If we take the NEF generated by the base measure in the corresponding Setting above as the representative of each type,
the quadratic coefficient \(a\) of the variance function is \(0,-1,1,1\), respectively.
\end{enumerate}
\end{fact}

\begin{definition}
\label{def:qvf-standard-base-measure}
For each type,
for the purposes of this paper, we call the base measure of the Setting in \cref{fact:qvf-casalis}~\ref{itm:qvf-casalis-classification} the \term{standard base measure}.
\end{definition}

\begin{maintheorem}
\label{thm:qvf-classification}
For each type of simple quadratic NEFs on \(\R^d\) and its standard base measure \(\mu\),
the sets of \(r>0\) for which \(rk_\mu\) and \(rk_\mu^\vee\), respectively, are log-Laplace transforms of positive measures on \(\R^d\) are given below.
\[
\begin{array}{c|c|c}
\multicolumn{3}{c}{\qvfclassificationheading{tab:qvf-classification}{\qvfclassificationtitle}}\\[5pt]
\text{type} & rk_\mu & rk_\mu^\vee \\
\hline
(PG)_k\ (0\leq k\leq d) & \R_{>0} & \R_{>0} \\
M & \Z_{>0} & \R_{>0} \\
H & \R_{>0} & \varnothing \\
(NM\text{-}ga)_k\ (0\leq k\leq d) & \R_{>0} & \left[\dfrac{d-1}{2},\infty\right)\cap\R_{>0}
\end{array}
\]
\end{maintheorem}

\begin{proof}
The table below lists the propositions in Sections~\ref{sec:qvf-pg-m-h}--\ref{sec:qvf-nm-k-equals-d} that prove the theorem for each type.
\[
  \begin{array}[b]{ll}
    (PG)_k & \text{\cref{prop:qvf-pg-jorgensen}}\\
    M & \text{\cref{prop:qvf-m-jorgensen}}\\
    H & \text{\cref{prop:qvf-h-jorgensen}}\\
    (NM\text{-}ga)_k\ (0\leq k<d) & \text{\cref{prop:qvf-nm-k-less-than-d-jorgensen,prop:qvf-nm-k-less-than-d-dual-set}}\\
    (NM\text{-}ga)_d & \text{\cref{prop:qvf-nm-k-equals-d-jorgensen,prop:qvf-nm-k-equals-d-dual-set}}
  \end{array}\qedhere
\]
\end{proof}

\section{Laplace transform representations}
\label{sec:qvf-laplace-operations}

Section~\ref{sec:qvf-laplace-basic-properties} describes how to construct new Laplace and log-Laplace transforms from known ones (\cref{lem:qvf-laplace-operations,lem:qvf-log-operations}).
Section~\ref{subsec:qvf-necessary-conditions} uses derivatives up to order four to derive a necessary condition for a function to be the log-Laplace transform of a positive measure (\cref{lem:qvf-fourth-order}).

\subsection{Laplace transform representations and their basic properties}
\label{sec:qvf-laplace-basic-properties}

\begin{definition}
\label{def:qvf-spaces}
Let \(E\) be a finite-dimensional real vector space and \(\varnothing\ne D\subset E\) be a connected open set.
Let \(\operatorname{Aff}(E)\) denote the set of affine functions on \(E\).
Define \(\mathcal L(D),\allowbreak\log\mathcal L(D),\allowbreak\operatorname{Aff}(D)\) by
\[
\begin{aligned}
\mathcal L(D)&:=\left\{f\colon D\to\R_{\ge0}\,\middle|\,
\begin{array}{@{}l@{}}
\text{for some nonnegative measure \(\lambda\) on \(E^\vee\)}\\
D\subset\operatorname{dom}L_\lambda,\quad f=L_\lambda\vert_D
\end{array}
  \right\},\\
\log\mathcal L(D)&:=\bigl\{\log f\colon D\to\R\bigm|f\in\mathcal L(D),\ f>0\bigr\},\\
\operatorname{Aff}(D)&:=\{T\vert_D\mid T\in\operatorname{Aff}(E)\}.
\end{aligned}
\]
Note that \(L_0=0,\ L_\lambda(x)>0\ (\lambda\ne0,\ x\in D\subset\operatorname{dom}L_\lambda)\).
By abuse of notation, we write \(f(x)\in\mathcal L(D)\) for \(f\in\mathcal L(D)\).
\end{definition}

\begin{note}
\label{note:qvf-membership-criterion}
Let \(E\) be a finite-dimensional real vector space and \(\mu\) be a base measure of an open NEF on \(E\).
For every \(r>0\),
by the definition of \(J(\mu),J^\vee(\mu)\),
we have
\[
\begin{aligned}
  r\in J(\mu)&\iff rk_\mu\in\log\mathcal L(\Theta_\mu),\\
  r\in J^\vee(\mu)&\iff rk_\mu^\vee\in\log\mathcal L(M_{F(\mu)}).
\end{aligned}
\]
\end{note}

Under the Laplace transform, the operations on measures described in Section~\ref{subsec:qvf-measures} induce the following operations on functions.

\begin{lemma}[{Basic constructions in \(\mathcal L(D)\)}]
\label{lem:qvf-laplace-operations}
Let \(E,E'\) be finite-dimensional real vector spaces and \(\varnothing\ne D\subset E,\ \varnothing\ne D'\subset E'\) be connected open sets.
The following hold.
\begin{enumerate}[label=\textup{(C\arabic*)},ref={(C\arabic*)},labelsep=0.5em,leftmargin=*,widest={\vbox{\hbox{1}\hbox{2}\hbox{3}\hbox{4}\hbox{5}\hbox{6}\hbox{7}}}]
\item\label{itm:qvf-laplace-combination}
\(\displaystyle 0,1\in\mathcal L(D).\)
Also, \(\mathcal L(D)\) is a convex cone.
Equivalently,
\[
  f,g\in\mathcal L(D),\quad a,b\ge0\quad\implies\quad af+bg\in\mathcal L(D).
\]
\item\label{itm:qvf-laplace-product}
\[
  f\in\mathcal L(D),\quad h\in\mathcal L(D')\quad\implies\quad f(x)h(y)\in\mathcal L(D\times D').
\]
\item\label{itm:qvf-laplace-convolution}
\[
  f\in\mathcal L(D),\quad g\in\mathcal L(D)\quad\implies\quad f(x)g(x)\in\mathcal L(D).
\]
\item\label{itm:qvf-laplace-exponential-multiple}
For every affine function \(a\colon E\to\R\),
\[
f\in\mathcal L(D)\implies e^{a(x)}f(x)\in\mathcal L(D).
\]
\item\label{itm:qvf-laplace-affine-pullback}
For every affine map \(T\colon E'\to E\),
\[
f\in\mathcal L(D),\ T(D')\subset D\implies f\circ T\in\mathcal L(D').
\]
\item\label{itm:qvf-laplace-mixture}
\begin{enumerate}[label=\textup{(\arabic*)},ref={(\arabic*)},labelsep=0.5em,leftmargin=*,widest={\vbox{\hbox{1}\hbox{2}}}]
\item\label{itm:qvf-laplace-integral}
Let \(\Omega\) be a measurable space and \(\alpha\) be a nonnegative measure on \(\Omega\).
Let \((\mu_t)_{t\in\Omega}\colon\Omega\to E^\vee\) be a kernel satisfying \(D\subset\operatorname{dom}L_{\mu_t}\ (t\in\Omega)\).
Set \(f_t:=L_{\mu_t}\vert_D\).
Then
\[
  \int_{\Omega} f_t(x)\,\dd\alpha(t)<\infty\quad(x\in D)
  \quad\implies\quad
  \int_{\Omega} f_t\,\dd\alpha(t)\in\mathcal L(D).
\]
\item\label{itm:qvf-laplace-series}
Let \((f_j)_{j\ge0}\) be a sequence in \(\mathcal L(D)\).
Then
\[
  \sum_{j=0}^\infty f_j(x)<\infty\quad(x\in D)
  \quad\implies\quad
  \sum_{j=0}^\infty f_j\in\mathcal L(D).
\]
\end{enumerate}
\item\label{itm:qvf-difference-quotient}
Let \(\varnothing\ne I\subset\R\) be an open interval and \(h\in C^\infty(I)\).
Define the difference quotient \(Dh\) by
\[
  (Dh)(x,y):=\begin{cases}
    \dfrac{h(y)-h(x)}{y-x} & (x\ne y),\\
    h'(x) & (x=y)
  \end{cases}\qquad((x,y)\in I^2).
\]
Then
\[
  h'\in\mathcal L(I)\quad\iff\quad Dh\in\mathcal L(I^2).
\]
\end{enumerate}
\end{lemma}
\begin{proof}
Let \(\mu,\nu\) be nonnegative measures on \(E^\vee\) satisfying \(f=L_\mu\vert_D,\ g=L_\nu\vert_D\).
Let \(\rho\) be a nonnegative measure on \((E')^\vee\) satisfying \(h=L_\rho\vert_{D'}\).
By \cref{note:qvf-laplace-sigma-finite}, each of \(\mu\), \(\nu\), and \(\rho\) is \(\sigma\)-finite.
\begin{enumerate}[label=\textup{(C\arabic*)},ref={(C\arabic*)},labelsep=0.5em,leftmargin=*,widest={\vbox{\hbox{1}\hbox{2}\hbox{3}\hbox{4}\hbox{5}\hbox{6}\hbox{7}}}]
\item
By the linearity of integration, we have
\[
  L_0=0,\qquad L_{\delta_0}=1,\qquad
  L_{a\mu+b\nu}(x)=af(x)+bg(x)\qquad(x\in D,\ a,b\ge0).
\]
In particular, the case of the zero function in \(\text{\ref{itm:qvf-laplace-product}--\ref{itm:qvf-laplace-affine-pullback}}\) holds immediately.
\item
By the formula of product measures, we have
\[
  L_{\mu\otimes\rho}(x,y)=f(x)h(y)\qquad((x,y)\in D\times D').
\]
\item
By the convolution formula, we have
\[
  L_{\mu*\nu}(x)=f(x)g(x)\qquad(x\in D).
\]
\item
Let \(a(x)=\langle x,b\rangle+c,\ T(\xi)=\xi+b\).
By the formula of pushforwards under affine maps, we have
\[
  L_{e^c T_\#\mu}(x)=e^c e^{\langle x,b\rangle}L_\mu(x)
  =e^{a(x)}f(x)\qquad(x\in D).
\]
\item
Let \(T(x)=Bx+\eta,\ B\in\operatorname{Lin}(E',E),\ \eta\in E\) and set \(\lambda:=e^{\langle\eta,\cdot\rangle}\mu\).
Since \(f\ne0\), \(\lambda\) is a \(\sigma\)-finite positive measure.
By the formula of pushforwards under affine maps and the formula of exponential tilts, we have
\begin{align*}
  L_{(B^\vee)_\#\lambda}(x)&=L_\lambda(Bx)\\
  &=L_\mu(Bx+\eta)=f(T(x))\qquad(x\in D').
\end{align*}
\item
\begin{enumerate}[label=\textup{(\arabic*)},ref={(\arabic*)},labelsep=0.5em,leftmargin=*,widest={\vbox{\hbox{1}\hbox{2}}}]
\item
By \cref{prop:qvf-mix}, we have
\[
  L_{\int_{\Omega}\mu_t\,\dd\alpha(t)}(x)=\int_{\Omega} L_{\mu_t}(x)\,\dd\alpha(t)=\int_{\Omega} f_t(x)\,\dd\alpha(t)<\infty\qquad(x\in D).
\]
\item
For each \(j\ge0\), by \(f_j\in\mathcal L(D)\), we can choose a nonnegative measure \(\mu_j\) on \(E^\vee\) satisfying \(f_j=L_{\mu_j}\vert_D\).
Applying \ref{itm:qvf-laplace-mixture}\ref{itm:qvf-laplace-integral} to the counting measure on \(\Z_{\ge0}\), we have
\[
  L_{\sum_{j\ge0}\mu_j}(x)=\sum_{j\ge0} f_j(x)<\infty\qquad(x\in D).
\]
\end{enumerate}
\item
Assume \(h'=L_\lambda\vert_I\in\mathcal L(I)\).
Define the map \(S\colon[0,1]\times\R\to\R^2\) by \(S(t,\xi):=((1-t)\xi,t\xi)\).
Direct calculation gives
\begin{align*}
  L_{S_\#(\dd t\vert_{[0,1]}\otimes\lambda)}(x,y)
  &=\int_0^1 h'((1-t)x+ty)\,\dd t\\
  &=(Dh)(x,y)\qquad((x,y)\in I^2).
\end{align*}
Conversely, assume \(Dh\in\mathcal L(I^2)\).
Applying \ref{itm:qvf-laplace-affine-pullback} with \(T(x)=(x,x)\), we have \(h'(x)=(Dh)(x,x)\in\mathcal L(I)\).\qedhere
\end{enumerate}
\end{proof}

\begin{corollary}
\label{cor:qvf-laplace-consequences}
Let \(E\) be a finite-dimensional real vector space and \(\varnothing\ne D\subset E\) be a connected open set.
The following hold.
\begin{enumerate}[label=\textup{(\roman*)},ref={(\roman*)},labelsep=0.5em,leftmargin=*,widest={\vbox{\hbox{\romannumeral1}\hbox{\romannumeral2}\hbox{\romannumeral3}\hbox{\romannumeral4}}}]
\item\label{itm:qvf-laplace-power-series}
Let \(c_j\ge0\ (j\ge0)\).
For every \(q\in\mathcal L(D)\),
we have
\[
  \sum_{j\ge0}c_j q(x)^j<\infty\quad(x\in D)
  \quad\implies\quad \sum_{j\ge0}c_j q^j\in\mathcal L(D).
\]
\item\label{itm:qvf-laplace-exponential}
\[
  u\in\mathcal L(D)\quad\implies\quad e^{ru}\in\mathcal L(D)\qquad(r>0).
\]
\item\label{itm:qvf-log-series}
\[
  u\in\mathcal L(D),\quad u<1\quad\implies\quad -\log(1-u)\in\mathcal L(D).
\]
\item\label{itm:qvf-gamma-composition}
\[
  \begin{cases}
    tu\in\log\mathcal L(D)\quad(t>0),\\
    u<0\quad\text{on }D
  \end{cases}
  \implies (-u)^{-r}\in\mathcal L(D)\quad(r>0).
\]
\end{enumerate}
\end{corollary}
\begin{proof}
\begin{enumerate}[label=\textup{(\roman*)},ref={(\roman*)},labelsep=0.5em,leftmargin=*,widest={\vbox{\hbox{\romannumeral1}\hbox{\romannumeral2}\hbox{\romannumeral3}\hbox{\romannumeral4}}}]
\item
Assume \(q\in\mathcal L(D),\ \sum_{j\ge0}c_jq(x)^j<\infty\ (x\in D)\).
By closure under nonnegative linear combinations and closure under products, we have \(c_jq^j\in\mathcal L(D)\ (j\ge0,\ q^0:=1)\).
By closure under countable sums, we have
\[
  \sum_{j\ge0}c_jq^j\in\mathcal L(D).
\]
\item
For \(u\in\mathcal L(D),\ r>0\), applying \ref{itm:qvf-laplace-power-series} with \(c_j=r^j/j!\), we have \(e^{ru}\in\mathcal L(D)\).
\item
Applying \ref{itm:qvf-laplace-power-series} with \(c_0=0,\ c_j=1/j\ (j\ge1)\), we have
\[
  -\log(1-u)=\sum_{j\ge1}\frac{u^j}{j}\in\mathcal L(D)\qquad(0\le u<1).
\]
\item
Assume \(tu\in\log\mathcal L(D)\ (t>0),\ u<0\).
Fix \(r>0\).
For each \(t>0\), by \(tu\in\log\mathcal L(D)\), we can choose a positive measure \(\mu_t\) on \(E^\vee\) satisfying \(L_{\mu_t}\vert_D=e^{tu}\).
By the gamma integral, we have
\[
  (-u(x))^{-r}
  =\frac1{\Gamma(r)}\int_0^\infty L_{\mu_t}(x)t^{r-1}\,\dd t<\infty
  \qquad(x\in D).
\]
Since the map \(t\mapsto L_{\mu_t}(x)=e^{tu(x)}\ (x\in D)\) is continuous, by \cref{lem:qvf-laplace-family-measurability}, \((\mu_t)_{t>0}\) is a kernel.
Hence, by closure under mixtures, we have \((-u)^{-r}\in\mathcal L(D)\).\qedhere
\end{enumerate}
\end{proof}

These results yield the following constructions for log-Laplace transforms.

\begin{lemma}[{Basic constructions in \(\log\mathcal L(D)\)}]
\label{lem:qvf-log-operations}
Let \(E\) be a finite-dimensional real vector space and \(\varnothing\ne D\subset E\) be a connected open set.
The following hold.
\begin{enumerate}[label=\textup{(\roman*)},ref={(\roman*)},labelsep=0.5em,leftmargin=*,widest={\vbox{\hbox{\romannumeral1}\hbox{\romannumeral2}\hbox{\romannumeral3}\hbox{\romannumeral4}}}]
\item\label{itm:qvf-log-addition}
\(\log\mathcal L(D)\) is an additive monoid.
Equivalently,
\[
  0\in\log\mathcal L(D),\qquad u,v\in\log\mathcal L(D)\implies u+v\in\log\mathcal L(D).
\]
\item\label{itm:qvf-log-units}
The totality of invertible elements of the additive monoid \(\log\mathcal L(D)\) is \(\operatorname{Aff}(D)\).
Equivalently,
\[
  u\in\operatorname{Aff}(D)\quad\iff\quad u,-u\in\log\mathcal L(D).
\]
\item\label{itm:qvf-log-affine-pullback}
Let \(E'\) be a finite-dimensional real vector space and \(\varnothing\ne D'\subset E'\) be a connected open set.
For every affine map \(T\colon E'\to E\),
\[
u\in\log\mathcal L(D),\ T(D')\subset D\implies u\circ T\in\log\mathcal L(D').
\]
\item\label{itm:qvf-class-sums}
Suppressing \(D\),
\begin{align}
  \mathcal L&\subset\log\mathcal L,\tag{a}\label{eq:qvf-l-subset-logl}\\
  \log\mathcal L+\log\mathcal L&=\log\mathcal L,\tag{b}\label{eq:qvf-logl-plus-logl}\\
  \log\mathcal L+\mathcal L&=\log\mathcal L.\tag{c}\label{eq:qvf-logl-plus-l}
\end{align}
\end{enumerate}
\end{lemma}
\begin{proof}
\begin{enumerate}[label=\textup{(\roman*)},ref={(\roman*)},labelsep=0.5em,leftmargin=*,widest={\vbox{\hbox{\romannumeral1}\hbox{\romannumeral2}\hbox{\romannumeral3}\hbox{\romannumeral4}}}]
\item
\(0=\log 1\in\log\mathcal L(D)\).
Also, \(e^u,e^v\in\mathcal L(D)\;(u,v\in\log\mathcal L(D))\).
By closure under products, we have
\[
  e^{u+v}=e^ue^v\in\mathcal L(D).
\]
\item
\(e^{\pm ru}=L_{e^{\pm rc}\delta_{\pm rb}}\vert_D\;(u(x)=\langle x,b\rangle+c,\ r>0)\).
Conversely, assume \(u,-u\in\log\mathcal L(D)\).
Since \(u\) is locally affine by \cref{fact:qvf-log-laplace-convexity}~\ref{itm:qvf-log-laplace-convex} and \(D\) is connected, we have \(u\in\operatorname{Aff}(D)\).
\item
For \(u\in\log\mathcal L(D)\), by \(e^u\in\mathcal L(D)\) and pullback under affine maps, we have
\[
  e^{u\circ T}=e^u\circ T\in\mathcal L(D').
\]
\item
Applying composition with the exponential function (\cref{cor:qvf-laplace-consequences}~\ref{itm:qvf-laplace-exponential}) with \(r=1\), we have \(\mathcal L(D)\subset\log\mathcal L(D)\).
By closure under sums, we also have \(\log\mathcal L+\log\mathcal L=\log\mathcal L\).
Hence, by \(0\in\mathcal L\), we have
\[
  \log\mathcal L=\log\mathcal L+\{0\}
  \subset\log\mathcal L+\mathcal L
  \subset\log\mathcal L+\log\mathcal L=\log\mathcal L.\qedhere
\]
\end{enumerate}
\end{proof}

\begin{note}
\label{note:qvf-mod-aff}
Let \(E\) be a finite-dimensional real vector space, \(\varnothing\ne D\subset E\) be a connected open set, and \(u,v\colon D\to\R\).
If \(u\equiv v\pmod{\operatorname{Aff}(D)}\),
by \cref{lem:qvf-log-operations}~\ref{itm:qvf-log-addition}--\ref{itm:qvf-log-units},
we have
\[
  u\in\log\mathcal L(D)\iff v\in\log\mathcal L(D).
\]
\end{note}

\begin{note}
\label{prop:qvf-dual-candidate}
Let \(E\) be a finite-dimensional real vector space, \(\varnothing\ne D\subset E\) be a connected open set, and \(r>0,\ k\colon D\to\R\).
Applying pullback under affine maps (\cref{lem:qvf-log-operations}~\ref{itm:qvf-log-affine-pullback}) with \(T=r^{-1}\mathrm{id},\,r\,\mathrm{id}\),
we have
\[
  rk\in\log\mathcal L(D)\iff \bigl(w\mapsto rk(w/r)\bigr)\in\log\mathcal L(rD).
\]
\end{note}

\subsection{Necessary conditions for membership in \texorpdfstring{\(\mathcal L\) and \(\log\mathcal L\)}{L and log L}}
\label{subsec:qvf-necessary-conditions}

For log-Laplace transforms of positive measures, the second-order moment condition is convexity.
Since convexity is preserved under multiplication by a positive constant, this condition imposes no restriction on the multiplier \(r>0\).
We therefore use the positive semidefiniteness of the moment matrix for polynomials of degree at most two (\cref{note:qvf-three-conditions}~\ref{itm:qvf-moment-psd}) to derive a necessary condition involving derivatives up to order four.

\begin{note}
\label{note:qvf-three-conditions}
Let \(\varnothing\ne D\subset\R^d\) be an open convex set and \(f\in C(D)\).
The following hold.
\begin{enumerate}[label=\textup{(\alph*)},ref={(\alph*)},labelsep=0.5em,leftmargin=*,widest={\vbox{\hbox{a}\hbox{b}\hbox{c}}}]
\item\label{itm:qvf-holomorphic-extension}
(Holomorphic extendibility)
\[
  f\in\log\mathcal L(D)\Longrightarrow
\exp f\text{ is extendible to a holomorphic function on }D+i\R^d
  .
\]
\item\label{itm:qvf-midpoint-psd}
(Positive definiteness of the kernel)
\[
  f\in\log\mathcal L(D)\implies \big[\exp f((p_i+p_j)/2)\big]_{i,j=1}^n\succeq0
  \qquad(n\ge1,\ p_1,\ldots,p_n\in D).
\]
\item\label{itm:qvf-moment-psd}
(Positive semidefiniteness of the moment matrix)
\[
  f\in\log\mathcal L(D)\implies \big[\partial^{\alpha+\beta}(\exp f)(p)\big]_{|\alpha|,|\beta|\le m}\succeq0
  \qquad(m\ge0,\ p\in D).
\]
Here, \(\alpha,\beta\in(\Z_{\ge0})^d\) are multi-indices, \(\partial=(\partial_1,\ldots,\partial_d)\) is the tuple of partial differential operators in the standard coordinates, and the size of the matrix is \(\binom{d+m}{m}\times\binom{d+m}{m}\).
For \(f\in C^{2m}(D)\), define a symmetric bilinear form \(\mathcal B_p\) on \(\R[x_1,\ldots,x_d]_{\le m}\) by
\[
  \mathcal B_p(P,R):=P(\partial)R(\partial)(\exp f)(p).
\]
Then the moment matrix is the matrix of \(\mathcal B_p\) in the monomial basis.
\end{enumerate}
Indeed, by the holomorphic extendibility (\cref{fact:qvf-log-laplace-convexity}~\ref{itm:qvf-fourier-laplace}),
\ref{itm:qvf-holomorphic-extension} holds.
Also, with the representation \(\exp f=L_\mu\vert_D\), \ref{itm:qvf-midpoint-psd} and \ref{itm:qvf-moment-psd} follow by an elementary calculation since the quadratic form of each matrix is an integral of a square.
For \ref{itm:qvf-midpoint-psd} and \ref{itm:qvf-moment-psd}, the converses also hold (\cref{rem:qvf-moment-hierarchies}).
\end{note}

In particular, taking one linear and one quadratic polynomial shows that the following \(2\times 2\) matrix is positive semidefinite.

\begin{lemma}
\label{lem:qvf-fourth-order}
Let \(\varnothing\ne D\subset\R^d\) be an open convex set and \(f\in\log\mathcal L(D)\).
Set \(g:=\nabla^2 f\).
Let \({v\in\R^d},\allowbreak\ {Q\in\operatorname{Sym}_d(\R)}\).
\[
  \begin{pmatrix}
    g(v^{\otimes2}) & (\nabla g)(v\otimes Q)\\
    (\nabla g)(v\otimes Q) & (\nabla^2g)(Q^{\otimes2})+2\|Q\|_g^2
  \end{pmatrix}_{\!p}\succeq0\quad(p\in D).
\]
Here, define a seminorm \(\lVert\cdot\rVert_{g_p}\) on \(\R^d\otimes\R^d\) by
\[
  \|Q\|_{g_p}^2:=\sum_{i,j,k,l=1}^d(g_p)_{ik}(g_p)_{jl}Q_{ij}Q_{kl}.
\]
\end{lemma}

\begin{proof}
Fix \(p\in D\).
By \(f\in\log\mathcal L(D)\), we can choose a positive measure \(\mu\) on \(\R^d\) satisfying \(\exp f=L_\mu\vert_D\).
Define a probability measure \(\mu_q\) on \(\R^d\) by
\[
  \dd\mu_q(x):=\rho_q(x)\,\dd\mu(x),\qquad
  \rho_q(x):=e^{\langle q,x\rangle-f(q)}\qquad(q\in D).
\]
Define \(z_q,A,B\) by
\[
  \begin{aligned}
    z_q&\colon \R^d\to \R^d,& x&\mapsto x-(\nabla f)_q\qquad(q\in D),\\
    A&\colon \R^d\to\R,& x&\mapsto \langle v,z_p(x)\rangle,\\
    B&\colon \R^d\to\R,& x&\mapsto \langle Q,z_p(x)^{\otimes2}-g_p\rangle.
  \end{aligned}
\]
Using the Gram matrix of \(A,B\in\R[x_1,\ldots,x_d]_{\le2}\) under \(\mathcal B_p\),
by the differentiation under the integral sign (\cref{fact:qvf-log-laplace-convexity}~\ref{itm:qvf-laplace-differentiation}) and the positive semidefiniteness of the moment matrix (\cref{note:qvf-three-conditions}~\ref{itm:qvf-moment-psd}), we have
\[
  \begin{pmatrix}
    \mathcal B_p(A,A) & \mathcal B_p(A,B)\\
    \mathcal B_p(A,B) & \mathcal B_p(B,B)
  \end{pmatrix}
  =
  e^{f(p)}
  \begin{pmatrix}
    \int A^2\,\dd\mu_p & \int AB\,\dd\mu_p\\
    \int AB\,\dd\mu_p & \int B^2\,\dd\mu_p
  \end{pmatrix}\succeq0.
\]

By \(\int_{\R^d}\rho_q\,\dd\mu=1\) and the differentiation under the integral sign (\cref{fact:qvf-log-laplace-convexity}~\ref{itm:qvf-laplace-differentiation}), we have
\begin{align*}
  \nabla_q\rho_q&=z_q\rho_q,
  &\int z_q\,\dd\mu_q&=0,\\
  \nabla_q^2\rho_q&=(z_q^{\otimes2}-g_q)\rho_q,
  &\int z_q^{\otimes2}\,\dd\mu_q&=g_q.
\end{align*}

Let \(H(q):=\int B\,\dd\mu_q\ (q\in D)\).
By \(z_p=z_q+(\nabla f)_q-(\nabla f)_p\), we have
\[
  H(q)=\big\langle g_q-g_p+\big((\nabla f)_q-(\nabla f)_p\big)^{\otimes2},Q\big\rangle.
\]
Hence, by the product rule, we have
\begin{align*}
  \int A^2\,\dd\mu_p
  &=g_p(v^{\otimes2}),\\
  \int AB\,\dd\mu_p
  &=(\nabla H)_p(v)
   =(\nabla g)_p(v\otimes Q),\\
  \int B^2\,\dd\mu_p
  &=(\nabla^2 H)_p(Q)
   =(\nabla^2g)_p(Q^{\otimes2})+2\|Q\|_{g_p}^2.\qedhere
\end{align*}
\end{proof}

\begin{remark}
\label{rem:qvf-moment-hierarchies}
Let \(\varnothing\ne D\subset\R^d\) be an open convex set.
For every \(n\ge1,\ m\ge0\),
define the sets \(\mathcal P_n(D),\mathcal M_m(D)\) by
\begin{align*}
  \mathcal P_n(D)&:=\{f\in C(D)\mid [\exp f((p_i+p_j)/2)]_{i,j=1}^{n}\succeq0\quad(p_1,\ldots,p_n\in D)\},\\
  \mathcal M_m(D)&:=\{f\in C^{2m}(D)\mid [\partial^{\alpha+\beta}(\exp f)(p)]_{|\alpha|,|\beta|\le m}\succeq0\quad(p\in D)\}.
\end{align*}
Suppressing \(D\),
\begin{align*}
  \log\mathcal L
  &=\bigcap_{n\ge1}\mathcal P_n\subset\cdots\subset\mathcal P_3\subset\mathcal P_2\subset\mathcal P_1=C(D)
&&\text{(\cref{fact:qvf-glockner})}
  \\
  \log\mathcal L
  &=\bigcap_{m\ge0}\mathcal M_m\subset\cdots\subset\mathcal M_2\subset\mathcal M_1\subset\mathcal M_0=C(D).
&&\text{(\cref{lem:qvf-all-moments})}
\end{align*}
Here, \(\mathcal P_2(D)\) coincides with the set of all continuous convex functions on \(D\).
\end{remark}

\section{Basic functions}
\label{sec:qvf-building-blocks}

As we will see in Sections~\ref{sec:qvf-pg-m-h}--\ref{sec:qvf-nm-k-equals-d}, the same univariate functions recur in the log-partition functions of the various types and in their Legendre transforms (see Appendix~\ref{sec:qvf-potentials} for a summary).
We use the closure properties from Section~\ref{sec:qvf-laplace-operations} to examine whether positive multiples and combinations of these functions can be represented as log-Laplace transforms of positive measures (\cref{lem:qvf-scalar-logl,prop:qvf-scalars}).

\subsection{Basic functions and their Legendre transforms}
\label{subsec:qvf-basic-functions}

\begin{definition}[{Basic functions}]
\label{set:qvf-basic-convex-functions}
Define a function \(f_\alpha\colon D_\alpha\to\R\) by
\[
\begin{array}{c|cc|cc}
  \multicolumn{5}{c}{\qvftableheading{tab:qvf-basic-functions}{Basic functions and their Legendre transforms}}\\[5pt]
  & \multicolumn{2}{c|}{\text{Definition}} & \multicolumn{2}{c}{\text{Legendre transform (\cref{def:qvf-legendre})}}\\
  \alpha & D_\alpha & f_\alpha(\theta) & D'_\alpha & f_\alpha^\vee(m)\\ \hline
  \mathsf N & \R & \theta^2/2 & \R & m^2/2\\
  \mathsf P & \R & e^\theta & (0,\infty) & m\log m-m\\
  \mathsf G & (-\infty,0) & -1-\log(-\theta) & (0,\infty) & -\log m\\
  \mathsf H & (-\pi/2,\pi/2) & -\log\cos\theta & \R & m\arctan m-\tfrac12\log(1+m^2).
\end{array}
\]
\end{definition}

\begin{definition}
\label{note:qvf-coordinate-exponentials}
Let \(m\in\Z_{\ge0}\).
Define a function \(q\colon\R^m\to\R_{\ge0}\) by
\[
  q(\theta):=\sum_{i=1}^m f_{\mathsf P}(\theta_i)
    =\sum_{i=1}^m e^{\theta_i}
    =\sum_{i=1}^m L_{\delta_{e_i}}(\theta)\in\mathcal L(\R^m).
\]
When \(m=0\),
set \(q(0):=0\).
\end{definition}

\subsection{Univariate measures and their log-Laplace transforms}

\begin{definition}[{Basic measures}]
\label{set:qvf-basic-measures}
Let \(r>0\).
Define positive measures \(\mathsf N_r,\mathsf P_r,\mathsf G_r,\mathsf H_r\) on \(\R\) by
\[
\begin{array}{c|l|c|l}
  \multicolumn{4}{c}{\qvftableheading{tab:qvf-measures}{Univariate measures and their log-Laplace transforms}}\\[5pt]
  & \text{Definition} & \multicolumn{2}{c}{\text{Log-Laplace transform}}\\
  \mu & \dd\mu(t) & \operatorname{dom}\ell_\mu & \ell_\mu(\theta)\\ \hline
  \mathsf N_r & \qvfcell{\dfrac{e^{-t^2/(2r)}}{\sqrt{2\pi r}}\,\dd t}
    & \R & rf_{\mathsf N}(\theta)\\
  \mathsf P_r & \qvfcell{\sum_{j\ge0}\frac{r^j}{j!}\,\delta_j(\dd t)}
    & \R & rf_{\mathsf P}(\theta)\\
  \mathsf G_r & \qvfcell{\dfrac{t^{r-1}}{\Gamma(r)}\,\mathbf1_{(0,\infty)}(t)\,\dd t}
    & (-\infty,0) & r(f_{\mathsf G}(\theta)+1)\\
  \mathsf H_r & \qvfcell{\dfrac{2^{r-2}}{\pi\Gamma(r)}
    \left|\Gamma\!\left(\dfrac{r+it}{2}\right)\right|^2\dd t}
    & (-\pi/2,\pi/2) & rf_{\mathsf H}(\theta).
\end{array}
\]
By \cref{fact:qvf-ghs-density-mgf},
\(\mathsf H_r\) is a probability measure on \(\R\).
\end{definition}

\begin{remark}
\citet[Table~1, pp.~70--71]{Morris1982} lists six classes of univariate NEFs with quadratic variance functions.
The four measures in \cref{set:qvf-basic-measures} correspond, respectively, to the normal, Poisson, gamma, and generalized hyperbolic secant (NEF-GHS) families.
\end{remark}

\begin{fact}[{\citet[Theorem~A]{Yahata2026}}]
\label{fact:qvf-nef-ghs}
Let \(p>0\).
Let \(\mathsf H_p\) be a probability measure on \(\R\) satisfying \(L_{\mathsf H_p}(z)=(\cos z)^{-p}\ (|z|<\pi/2)\).
Then
\[
  k_{\mathsf H_p}^\vee\notin\log\mathcal L(\R).
\]
\end{fact}

\subsection{Representing basic functions as log-Laplace transforms}

In Section~\ref{sec:qvf-nm-k-less-than-d}, we use the functions obtained by adding the correction term \(-\frac12\log s\) to \(sf_\alpha^\vee(x/s)\) for \(\alpha=\mathsf N,\mathsf P\) (\cref{lem:qvf-scalar-logl}~\eqref{itm:qvf-logl-normal}, \eqref{itm:qvf-logl-poisson}).
In Section~\ref{sec:qvf-nm-k-equals-d}, we use finite differences of \(f_{\mathsf P}^\vee\) (\cref{lem:qvf-scalar-logl}~\eqref{itm:qvf-poisson-difference}).
To represent these functions as log-Laplace transforms of positive measures, we first study both the Laplace transforms of the pushforward measures associated with the basic functions and the remainder in Stirling's approximation.

\begin{definition}[{Laplace transforms of pushforward measures associated with the basic functions}]
\label{set:qvf-basic-integrals}
For each \(\alpha\in\{f_{\mathsf N},f_{\mathsf P},\log(1+f_{\mathsf P})\}\),
define a map \(T_\alpha\colon\R\to\R^2\) by
\[
  T_\alpha(\theta):=(\theta,-\alpha(\theta)).
\]
Let \(I_\alpha\) denote the Laplace transform of the pushforward under \(T_\alpha\) of Lebesgue measure.
Equivalently,
\[
  I_\alpha(x,s):=L_{(T_\alpha)_\#(\dd\theta)}(x,s)
  =\int_{\R}e^{x\theta-s\alpha(\theta)}\,\dd\theta.
\]
Then
we have
\begin{align*}
  I_{f_{\mathsf N}}(x,s)&=\sqrt{\frac{2\pi}{s}}\,e^{x^2/(2s)}
    \in\mathcal L(\R\times(0,\infty)),\\
  I_{f_{\mathsf P}}(x,s)&=\frac{\Gamma(x)}{s^x}
    \in\mathcal L((0,\infty)^2),\\
  I_{\log(1+f_{\mathsf P})}(x,s)&=\operatorname{Beta}(x,s-x)
    \in\mathcal L(\{(x,s):0<x<s\}).
\end{align*}
By \(u=e^\theta/(1+e^\theta)\) and \cref{fact:qvf-euler-beta},
we have
\[
  I_{\log(1+f_{\mathsf P})}(x,s)
  =\int_0^1u^{x-1}(1-u)^{s-x-1}\,\dd u
  =\operatorname{Beta}(x,s-x)\qquad(0<x<s).
\]
\end{definition}

In the proof of \cref{lem:qvf-scalar-logl} and in Section~\ref{subsec:qvf-nm-two-half-construction}, we express \(f_{\mathsf P}^\vee(x)=x\log x-x\) in terms of the gamma function.
To handle the resulting correction term, we introduce the following function derived from Stirling's approximation.

\begin{definition}[{Stirling remainder}]
\label{set:qvf-stirling-remainder}
Define a function \(f_{\mathrm{St}}\) by
\[
  \begin{aligned}
    f_{\mathrm{St}}&\colon(1/2,\infty)\to\R,\\
    x&\longmapsto x\left(
      \left(x-\frac{1}{2}\right)\log\!\left(x-\frac{1}{2}\right)
      -\left(x-\frac{1}{2}\right)+\frac{1}{2}\log(2\pi)-\log\Gamma(x)
    \right).
  \end{aligned}
\]
\end{definition}

\begin{fact}[{\citet[Equation~(1.25), p.~158, Theorem~1.1~(1), (6), p.~159, and proof, p.~161]{Qi2014}}]
\label{fact:qvf-qi}
Define a function \(b\) by
\[
  \log\Gamma(x+1)=\tfrac12\log(2\pi)
  +(x+\tfrac12)\log\frac{x+1/2}{e}+b(x)
  \qquad(x>-1/2).
\]
Define a function \(h_2\) by
\[
  \begin{aligned}
    h_2(t)&:=e^{4t}(t-2)+2te^{3t}-2e^{2t}(t-2)\\
    &\quad+2te^t(2t-1)+t-2\qquad(t>0).
  \end{aligned}
\]
Then
\[
  1-\frac{e^t}{2t}+\frac1{e^{2t}-1}\le0,\qquad h_2(t)\ge0\qquad(t>0).
\]
Also, \[
  \begin{aligned}
    b(x)&=\int_0^\infty\left(1-\frac{e^t}{2t}+\frac1{e^{2t}-1}\right)
    \frac{e^{-2(x+1)t}}t\,\dd t,\\
    -(x+1)b(x)-\frac1{24}
    &=\frac14\int_0^\infty\frac{h_2(t)e^{-(2x+1)t}}{t^3(e^{2t}-1)^2}\,\dd t\quad(x>-1/2).
  \end{aligned}
\]
\end{fact}

These integral formulas allow us to represent \(f_{\mathrm{St}}\) and \(-Df_{\mathrm{St}}\) as Laplace transforms of nonnegative measures.
We use these representations in the construction at the critical value in dimension two (\cref{lem:qvf-component-transforms}).

\begin{lemma}
\label{lem:qvf-stirling-remainder}
We have
\[
  f_{\mathrm{St}},\ -f_{\mathrm{St}}'\in\mathcal L((1/2,\infty)),
  \qquad -Df_{\mathrm{St}}\in\mathcal L((1/2,\infty)^2).
\]
\end{lemma}
\begin{proof}
Define a nonnegative measure \(\rho\) on \((0,\infty)\) by
\[
  \dd\rho(t):=\frac{e^t h_2(t)}{4t^3(e^{2t}-1)^2}\,\dd t.
\]
Let \(u>1/2\).
By the definition of \(f_{\mathrm{St}}\) (\cref{set:qvf-stirling-remainder}) and \cref{fact:qvf-qi}, we have \(f_{\mathrm{St}}(u)=-u\,b(u-1)\).
Substituting \(x=u-1\), we obtain
\begin{align*}
  \frac{f_{\mathrm{St}}(u)}u
    &=\int_0^\infty\left(\frac{e^s}{2s}-1-\frac1{e^{2s}-1}\right)
      \frac{e^{-2us}}s\,\dd s\\
    &=\int_0^\infty e^{-(u-1/2)t}
      \left(\frac1{t^2}-\frac1{2t\sinh(t/2)}\right)\dd t\quad(t=2s),\\
  f_{\mathrm{St}}(u)&=\frac1{24}+\int_0^\infty e^{-2ut}\,\dd\rho(t)\\
    &=L_{\frac1{24}\delta_0+(-2\mathrm{id})_\#\rho}(u).
\end{align*}
By the differentiation under the integral sign (\cref{fact:qvf-log-laplace-convexity}~\ref{itm:qvf-laplace-differentiation}), we have
\[
  -f_{\mathrm{St}}'(u)=\int_0^\infty 2t e^{-2ut}\,\dd\rho(t).
\]
Hence
\[
  f_{\mathrm{St}},-f_{\mathrm{St}}'\in\mathcal L((1/2,\infty)).
\]
Applying the construction using difference quotients (\cref{lem:qvf-laplace-operations}~\ref{itm:qvf-difference-quotient}) with \(h=-f_{\mathrm{St}}\), we also have \(-Df_{\mathrm{St}}\in\mathcal L((1/2,\infty)^2)\).
\end{proof}

The functions \(u_{\mathsf N}\) and \(u_{\mathsf P}\) in the next lemma share the correction term \(\tfrac12 f_{\mathsf G}^\vee(s)\).
Section~\ref{sec:qvf-nm-k-less-than-d} shows how the sum of these correction terms yields the threshold for \(J^\vee(\mu)\) (\cref{prop:qvf-nm-k-less-than-d-dual-set}).

\begin{lemma}
\label{lem:qvf-scalar-logl}
We have
\begin{align}
  u_{\mathsf N}(x,s):=sf_{\mathsf N}^\vee(x/s)+\tfrac12 f_{\mathsf G}^\vee(s)
    &\in\log\mathcal L(D'_{\mathsf N}\times(0,\infty)),\tag{i}\label{itm:qvf-logl-normal}\\
  u_{\mathsf P}(x,s):=sf_{\mathsf P}^\vee(x/s)+\tfrac12 f_{\mathsf G}^\vee(s)
    &\in\log\mathcal L(D'_{\mathsf P}\times(0,\infty)).\tag{ii}\label{itm:qvf-logl-poisson}
\end{align}

Moreover,
we have
\begin{align}
  \bigl(x\mapsto f_{\mathsf P}^\vee(x)-f_{\mathsf P}^\vee(x+\delta)\bigr)&\in\log\mathcal L(D'_{\mathsf P})
  \qquad(\delta>0).\tag{iii}\label{itm:qvf-poisson-difference}
\end{align}
\end{lemma}
\begin{proof}
\begin{enumerate}[label=\textup{(\roman*)},ref={(\roman*)},labelsep=0.5em,leftmargin=*,widest={\vbox{\hbox{\romannumeral1}\hbox{\romannumeral2}\hbox{\romannumeral3}}}]
\item
By \(I_{f_{\mathsf N}}\) of \cref{set:qvf-basic-integrals}, we have
\[
  \exp\!\left(sf_{\mathsf N}^\vee(x/s)+\tfrac12 f_{\mathsf G}^\vee(s)\right)
  =\frac{1}{\sqrt{2\pi}}\,I_{f_{\mathsf N}}(x,s)
  \in\mathcal L(D'_{\mathsf N}\times(0,\infty)).
\]
\item
We prove \(u_{\mathsf P}\in\log\mathcal L(D'_{\mathsf P}\times(0,\infty))\).
Set \(u:=x+1/2\).
By the definition of \(f_{\mathrm{St}}\) (\cref{set:qvf-stirling-remainder}) and \(I_{f_{\mathsf P}}\) of \cref{set:qvf-basic-integrals}, we have
\begin{align*}
  u_{\mathsf P}(x,s)&=f_{\mathsf P}^\vee(x)-u\log s\\
  &=\log I_{f_{\mathsf P}}(u,s)+\frac{f_{\mathrm{St}}(u)}{u}-\tfrac12\log(2\pi)\\
  &\equiv\underbrace{\log I_{f_{\mathsf P}}(u,s)}_{h}
    +\underbrace{\frac{f_{\mathrm{St}}(u)}{u}}_{g}
    \pmod{\operatorname{Aff}(D'_{\mathsf P}\times(0,\infty))}.
\end{align*}
By \(I_{f_{\mathsf P}}\) of \cref{set:qvf-basic-integrals} and pullback under affine maps, we have
\[
  h=\log I_{f_{\mathsf P}}(x+1/2,s)\in\log\mathcal L(D'_{\mathsf P}\times(0,\infty)).
\]
Next, by the basic properties of \(f_{\mathrm{St}}\) (\cref{lem:qvf-stirling-remainder}) and \(1/u=L_{\mathsf G_1}(-u)\), we have
\[
  g=\frac{f_{\mathrm{St}}(u)}{u}\in\mathcal L(D'_{\mathsf P}\times(0,\infty)).
\]
Hence, by \(\log\mathcal L+\mathcal L=\log\mathcal L\), we have
\[
  u_{\mathsf P}\in\log\mathcal L(D'_{\mathsf P}\times(0,\infty)).
\]
\item
Fix \(\delta>0\).
We prove \(f_{\mathsf P}^\vee(x)-f_{\mathsf P}^\vee(x+\delta)\in\log\mathcal L(D'_{\mathsf P})\).
By \((f_{\mathsf P}^\vee)'(x)=\log x\) and integration by parts, we have
\begin{align*}
  f_{\mathsf P}^\vee(x)-f_{\mathsf P}^\vee(x+\delta)
  &=-\int_0^\delta\log(x+t)\,\dd t\\
  &=-\bigl[t\log(x+t)\bigr]_0^\delta+\int_0^\delta\frac{t}{x+t}\,\dd t\\
  &=\underbrace{\delta f_{\mathsf G}^\vee(x+\delta)}_{h}
    +\underbrace{\int_0^\delta\frac{t}{x+t}\,\dd t}_{g}.
\end{align*}
Since \(-t(x+\delta)\in\operatorname{Aff}(D'_{\mathsf P})\subset\log\mathcal L(D'_{\mathsf P})\ (t>0)\), applying the construction of \((-u)^{-r}\) (\cref{cor:qvf-laplace-consequences}~\ref{itm:qvf-gamma-composition}) with \(u(x)=-(x+\delta)<0,\ r=\delta\), we have
\[
  h=-\delta\log(x+\delta)=\log\bigl((x+\delta)^{-\delta}\bigr)\in\log\mathcal L(D'_{\mathsf P}).
\]
Next, by Tonelli's theorem, we have
\begin{align*}
  g(x)&=\int_0^\delta\frac{t}{x+t}\,\dd t\\
  &=\int_0^\infty e^{-xy}\left(\int_0^\delta t e^{-ty}\,\dd t\right)\dd y
    \qquad(x>0).
\end{align*}
Define a nonnegative measure \(\nu\) on \((0,\infty)\) by
\[
  \nu(\dd y):=\left(\int_0^\delta te^{-ty}\,\dd t\right)\dd y.
\]
Since \(0\le g(x)\le\delta\ (x>0)\), by the definition of a pushforward, we have
\[
  g(x)=\int_0^\delta\frac{t}{x+t}\,\dd t
  =L_{(-\mathrm{id})_\#\nu}(x)\in\mathcal L(D'_{\mathsf P}).
\]
Hence, by \(\log\mathcal L+\mathcal L=\log\mathcal L\), we have
\[
  f_{\mathsf P}^\vee(x)-f_{\mathsf P}^\vee(x+\delta)=h+g\in\log\mathcal L(D'_{\mathsf P}).\qedhere
\]
\end{enumerate}
\end{proof}

\begin{lemma}
\label{prop:qvf-scalars}
Let \(r>0\).
The following hold.
\begin{enumerate}[label=\textup{(\roman*)},ref={(\roman*)},labelsep=0.5em,leftmargin=*,widest={\vbox{\hbox{\romannumeral1}\hbox{\romannumeral2}\hbox{\romannumeral3}\hbox{\romannumeral4}}}]
\item
\(\displaystyle rf_{\mathsf N}\in\log\mathcal L(D_{\mathsf N}),\ rf_{\mathsf N}^\vee\in\log\mathcal L(D'_{\mathsf N}).\)
\item
\(\displaystyle rf_{\mathsf P}\in\log\mathcal L(D_{\mathsf P}),\ rf_{\mathsf P}^\vee\in\log\mathcal L(D'_{\mathsf P}).\)
\item
\(\displaystyle rf_{\mathsf G}\in\log\mathcal L(D_{\mathsf G}),\ rf_{\mathsf G}^\vee\in\log\mathcal L(D'_{\mathsf G}).\)
\item
\(\displaystyle rf_{\mathsf H}\in\log\mathcal L(D_{\mathsf H}),\ rf_{\mathsf H}^\vee\notin\log\mathcal L(D'_{\mathsf H}).\)
\end{enumerate}
\end{lemma}
\begin{proof}
Let \(r>0\).
\begin{enumerate}[label=\textup{(\roman*)},ref={(\roman*)},labelsep=0.5em,leftmargin=*,widest={\vbox{\hbox{\romannumeral1}\hbox{\romannumeral2}\hbox{\romannumeral3}\hbox{\romannumeral4}}}]
\item
\[
  r f_{\mathsf N}(x)=r f_{\mathsf N}^\vee(x)
  =\tfrac r2 x^2=\ell_{\mathsf N_r}(x)\qquad(x\in\R).
\]
\item
By \(f_{\mathsf P}\) of \cref{set:qvf-basic-convex-functions}, we have
\[
  f_{\mathsf P}(\theta)=e^\theta=L_{\delta_1}(\theta)\in\mathcal L(D_{\mathsf P}).
\]
Hence, by \cref{cor:qvf-laplace-consequences}~\ref{itm:qvf-laplace-exponential}, we have
\[
  e^{r f_{\mathsf P}}\in\mathcal L(D_{\mathsf P}),\qquad
  r f_{\mathsf P}\in\log\mathcal L(D_{\mathsf P}).
\]
Next, by \(u_{\mathsf P}\in\log\mathcal L\) (\cref{lem:qvf-scalar-logl}~\eqref{itm:qvf-logl-poisson}) and pullback under affine maps (\cref{lem:qvf-log-operations}~\ref{itm:qvf-log-affine-pullback}) with \(T(x)=(x,1)\), we have \(f_{\mathsf P}^\vee(x)+\tfrac12 f_{\mathsf G}^\vee(1)=f_{\mathsf P}^\vee(x)\in\log\mathcal L(D'_{\mathsf P})\).
Hence, applying pullback under affine maps (\cref{lem:qvf-log-operations}~\ref{itm:qvf-log-affine-pullback}) with \(T(x)=rx\), we have \(f_{\mathsf P}^\vee(rx)\in\log\mathcal L(D'_{\mathsf P})\).
Direct calculation gives
\begin{align*}
  r f_{\mathsf P}^\vee(x)&=f_{\mathsf P}^\vee(rx)-rx\log r\\
    &\equiv f_{\mathsf P}^\vee(rx)\pmod{\operatorname{Aff}(D'_{\mathsf P})}.
\end{align*}
Hence \(r f_{\mathsf P}^\vee\in\log\mathcal L(D'_{\mathsf P})\).
\item
By the gamma integral, we have
\[
  \begin{aligned}
    r f_{\mathsf G}(\theta)&=-r+\ell_{\mathsf G_r}(\theta)=r(\ell_{\mathsf G_1}(\theta)-1)\in\log\mathcal L(D_{\mathsf G}),\\
    r f_{\mathsf G}^\vee(x)&=\ell_{\mathsf G_r}(-x)\in\log\mathcal L(D'_{\mathsf G}).
  \end{aligned}
\]
\item
By \cref{fact:qvf-ghs-density-mgf}, we have
\[
  r f_{\mathsf H}(z)=-r\log\cos z=k_{\mathsf H_r}(z)\in\log\mathcal L(D_{\mathsf H}).
\]
Substituting \(z=(k'_{\mathsf H_r})^{-1}(y)=\arctan(y/r)\), we obtain
\[
  k_{\mathsf H_r}^\vee(y)=yz+r\log\cos z=r f_{\mathsf H}^\vee(y/r)
  \qquad(y\in\R).
\]
By \cref{fact:qvf-nef-ghs} and \cref{prop:qvf-dual-candidate}, we have
\[
  r f_{\mathsf H}^\vee\notin\log\mathcal L(\R).\qedhere
\]
\end{enumerate}
\end{proof}

\begin{note}
\label{note:qvf-reciprocal}
By the lemma on positive constant multiples (\cref{prop:qvf-scalars}),
we have
\[
  \frac1x=e^{f_{\mathsf G}^\vee(x)}\in\mathcal L((0,\infty)).
\]
\end{note}

\section{The \texorpdfstring{\((PG)_k\), \(M\), and \(H\)}{(PG)k, M, and H} types}
\label{sec:qvf-pg-m-h}

For types \((PG)_k\) and \(M\), we combine the basic functions from Section~\ref{sec:qvf-building-blocks} to show that \(J^\vee(\mu)=\mathbb R_{>0}\) (\cref{prop:qvf-pg-jorgensen,prop:qvf-m-jorgensen}).
For type \(H\), we restrict \(k_\mu^\vee\) to a suitable line, reducing the proof of \(J^\vee(\mu)=\varnothing\) to the one-dimensional case (\cref{prop:qvf-h-jorgensen}).

\subsection{The \texorpdfstring{\((PG)_k\)}{(PG)k} type}

\begin{setting}
\label{set:qvf-pg}
Let \(d\in\Z_{\ge1},\ k\in\{0,\ldots,d\}\).
We take the following measure \(\mu_{PG,k}\) as a base measure.
\[
  \mu:=\mu_{PG,k}
  :=
  \mathsf P_1^{\otimes k}\otimes\mathsf N_1^{\otimes(d-k)}
  \qquad\text{on }\R^k\times\R^{d-k}.
\]
Here we omit the first factor if \(k=0\) and the second factor if \(k=d\).
\end{setting}

\begin{lemma}[{Basic properties of the \((PG)_k\) type}]
\label{lem:qvf-pg-quantities}
We have
\begin{align}
  \Theta_\mu&=\R^k\times\R^{d-k},\tag{i}\label{itm:qvf-pg-theta}\\
  k_\mu(\theta,z)&=q(\theta)+\frac{\|z\|^2}{2}
  \qquad\bigl((\theta,z)\in \Theta_\mu\bigr),\tag{ii}\label{itm:qvf-pg-cumulant}\\
  M_{F(\mu)}&=(\R_{>0})^k\times\R^{d-k},\tag{iii}\label{itm:qvf-pg-mean}\\
  k_\mu^\vee(m,y)&=\sum_{i=1}^k f_{\mathsf P}^\vee(m_i)+\sum_{j=1}^{d-k} f_{\mathsf N}^\vee(y_j)
  \qquad\bigl((m,y)\in M_{F(\mu)}\bigr).\tag{iv}\label{itm:qvf-pg-dual}
\end{align}
\end{lemma}

\begin{proof}
By the formula of product measures and the Laplace transforms of \(\mathsf P_1\) and \(\mathsf N_1\) in \cref{set:qvf-basic-measures}, we obtain \eqref{itm:qvf-pg-theta}--\eqref{itm:qvf-pg-mean}.
By the Legendre transforms of \(f_{\mathsf P}\) and \(f_{\mathsf N}\) in \cref{set:qvf-basic-convex-functions}, \eqref{itm:qvf-pg-dual} holds.
\end{proof}

\begin{proposition}
\label{prop:qvf-pg-jorgensen}
\begin{enumerate}[label=\textup{(\roman*)},ref={(\roman*)},labelsep=0.5em,leftmargin=*,widest={\vbox{\hbox{\romannumeral1}\hbox{\romannumeral2}}}]
\item
For every \(r>0\),
\(rk_{\mu_{PG,k}}\) is a log-Laplace transform of a positive measure on \(\R^k\times\R^{d-k}\).
Equivalently,
\[
  J(\mu_{PG,k})=\R_{>0}.
\]
\item
For every \(r>0\),
\(rk_{\mu_{PG,k}}^\vee\) is a log-Laplace transform of a positive measure on \(\R^k\times\R^{d-k}\).
Equivalently,
\[
  J^\vee(\mu_{PG,k})=\R_{>0}.
\]
\end{enumerate}
\end{proposition}

\begin{proof}
Let \(r>0\).
By the lemma on positive constant multiples (\cref{prop:qvf-scalars}) and the formula of product measures, we have
\[
  rk_\mu\in\log\mathcal L(\Theta_\mu),\qquad
  rk_\mu^\vee\in\log\mathcal L(M_{F(\mu)}).\qedhere
\]
\end{proof}

\subsection{The \texorpdfstring{\(M\)}{M} type}

\begin{setting}
\label{set:qvf-m}
Let \(d\in\Z_{\ge1}\).
Let \(e_1,\dots,e_d\) denote the standard basis of \(\R^d\).
We take the following measure \(\mu_M\) as a base measure.
\[
  \mu:=\mu_M:=\delta_0+\sum_{i=1}^d\delta_{e_i}
  \qquad\text{on }\R^d.
\]
\end{setting}

\begin{fact}[{\citet[Proposition~5.2~(1), pp.~209--210]{Letac1989}}]
\label{fact:qvf-m-powers}
We have
\[
  M_{F(\mu)}=\{m\in(\R_{>0})^d\mid |m|<1\},\qquad J(\mu)=\Z_{>0}.
\]
\end{fact}

\begin{fact}[{\citet[\S7.2, p.~17]{Letac2022}}]
\label{fact:qvf-m-inverse}
\[
(\nabla k_\mu)^{-1}(m)=\left(\log\frac{m_i}{1-|m|}\right)_{i=1}^d\quad(m\in M_{F(\mu)}).
\]
Also, there exists a positive measure \(\nu\) on \(\R^d\) such that
\[
\log L_\nu(-m)=\sum_{i=1}^d m_i\log m_i+(1-|m|)\log(1-|m|)\quad(m\in M_{F(\mu)}).
\]
\end{fact}

\begin{lemma}[{Basic properties of the \(M\) type}]
\label{lem:qvf-m-quantities}
We have
\begin{align}
  \Theta_\mu&=\R^d,\tag{i}\label{itm:qvf-m-theta}\\
  k_\mu(\theta)&=\log(1+q(\theta))
  \qquad\bigl(\theta\in \Theta_\mu\bigr),\tag{ii}\label{itm:qvf-m-cumulant}\\
  M_{F(\mu)}&=\left\{m\in(\R_{>0})^d\,\middle|\,|m|<1\right\},\tag{iii}\label{itm:qvf-m-mean}\\
  k_\mu^\vee(m)&=1+\sum_{i=1}^d f_{\mathsf P}^\vee(m_i)+f_{\mathsf P}^\vee(1-|m|)
  \qquad\bigl(m\in M_{F(\mu)}\bigr).\tag{iv}\label{itm:qvf-m-dual}
\end{align}
\end{lemma}

\begin{proof}
By the definition of \(\mu_M\) and \cref{fact:qvf-m-powers}, we obtain \eqref{itm:qvf-m-theta}--\eqref{itm:qvf-m-mean}.
By \cref{fact:qvf-m-inverse}, \eqref{itm:qvf-m-dual} holds.
\end{proof}

\begin{proposition}
\label{prop:qvf-m-jorgensen}
\begin{enumerate}[label=\textup{(\roman*)},ref={(\roman*)},labelsep=0.5em,leftmargin=*,widest={\vbox{\hbox{\romannumeral1}\hbox{\romannumeral2}}}]
\item
For every \(r>0\),
\(rk_{\mu_M}\) is a log-Laplace transform of a positive measure on \(\R^d\) if and only if \(r\in\Z_{>0}\).
Equivalently,
\[
  J(\mu_M)=\Z_{>0}.
\]
\item
For every \(r>0\),
\(rk_{\mu_M}^\vee\) is a log-Laplace transform of a positive measure on \(\R^d\).
Equivalently,
\[
  J^\vee(\mu_M)=\R_{>0}.
\]
\end{enumerate}
\end{proposition}

\begin{proof}
Let \(r>0\).
\begin{enumerate}[label=\textup{(\roman*)},ref={(\roman*)},labelsep=0.5em,leftmargin=*,widest={\vbox{\hbox{\romannumeral1}\hbox{\romannumeral2}}}]
\item
By \cref{fact:qvf-m-powers}, we have \(J(\mu_M)=\Z_{>0}\).
\item
By \cref{prop:qvf-scalars} and pullback under affine maps, we have
\[
  rf_{\mathsf P}^\vee(m_i),\ rf_{\mathsf P}^\vee(1-|m|)\in\log\mathcal L(M_{F(\mu)}).
\]
Hence, by \cref{lem:qvf-m-quantities}~\eqref{itm:qvf-m-dual} and \cref{lem:qvf-log-operations}~\ref{itm:qvf-log-addition}--\ref{itm:qvf-log-units}, we have \(rk_\mu^\vee\in\log\mathcal L(M_{F(\mu)})\).\qedhere
\end{enumerate}
\end{proof}

\subsection{The \texorpdfstring{\(H\)}{H} type}

\begin{setting}
\label{set:qvf-h}
Let \(d\in\Z_{\ge1}\).
With the probability measure \(\mathsf H_p\) on \(\R\) from \cref{set:qvf-basic-measures},
we take the following measure \(\mu_H\) as a base measure.
\[
  \mu:=\mu_H
  :=
  \sum_{a\in(\Z_{\geq0})^{d-1}}
  \frac{|a|!}{a!}\,
  \delta_a\otimes\mathsf H_{|a|+1}
  \qquad\text{on }\R^{d-1}\times\R.
\]
\end{setting}

\begin{fact}[{\citet[\S2.2~(d), pp.~1835--1836]{Casalis1996}}]
\label{fact:qvf-h-casalis}
We have
\[
\begin{aligned}
  (\theta,z)\in\Theta_\mu&\iff q(\theta)<\cos z\qquad(|z|<\pi/2),\\
  L_\mu(\theta,z)&=\frac1{\cos z-q(\theta)}\qquad((\theta,z)\in\Theta_\mu),\\
  M_{F(\mu)}&=(\R_{>0})^{d-1}\times\R.
\end{aligned}
\]
\end{fact}

\begin{lemma}[{Basic properties of the \(H\) type}]
\label{lem:qvf-h-quantities}
We have
\begin{align}
  \Theta_\mu&=\left\{(\theta,z)\in\R^{d-1}\times\R\,\middle|\, |z|<\frac{\pi}{2},\ q(\theta)<\cos z\right\},\tag{i}\label{itm:qvf-h-theta}\\
  k_\mu(\theta,z)&=-\log(\cos z-q(\theta))
  \qquad\bigl((\theta,z)\in \Theta_\mu\bigr),\tag{ii}\label{itm:qvf-h-cumulant}\\
  M_{F(\mu)}&=(\R_{>0})^{d-1}\times\R,\tag{iii}\label{itm:qvf-h-mean}\\
  k_\mu^\vee(m,y)&=\sum_{i=1}^{d-1} f_{\mathsf P}^\vee(m_i)-f_{\mathsf P}^\vee(1+|m|)-1\notag\\
  &\quad{}+(1+|m|)f_{\mathsf H}^\vee\!\left(\frac{y}{1+|m|}\right)
  \qquad\bigl((m,y)\in M_{F(\mu)}\bigr).\tag{iv}\label{itm:qvf-h-dual}
\end{align}
\end{lemma}

\begin{proof}
By \(\delta_0\otimes\mathsf H_1\le\mu\), we have \(\Theta_\mu\subset\R^{d-1}\times\operatorname{dom}L_{\mathsf H_1}=\R^{d-1}\times(-\pi/2,\pi/2)\).
Hence, by \cref{fact:qvf-h-casalis}, we obtain \eqref{itm:qvf-h-theta}--\eqref{itm:qvf-h-mean}.
Direct calculation gives
\[
  (\nabla k_\mu)^{-1}(m,y)
  =\left(\left(\log\frac{m_i\cos z}{1+|m|}\right)_{i=1}^{d-1},z\right),
  \qquad z:=\arctan\frac{y}{1+|m|}.
\]
Hence, by the definition of \(k_\mu^\vee\), \eqref{itm:qvf-h-dual} holds.
\end{proof}

\begin{proposition}
\label{prop:qvf-h-jorgensen}
\begin{enumerate}[label=\textup{(\roman*)},ref={(\roman*)},labelsep=0.5em,leftmargin=*,widest={\vbox{\hbox{\romannumeral1}\hbox{\romannumeral2}}}]
\item
For every \(r>0\),
\(rk_{\mu_H}\) is a log-Laplace transform of a positive measure on \(\R^{d-1}\times\R\).
Equivalently,
\[
  J(\mu_H)=\R_{>0}.
\]
\item
For every \(r>0\),
\(rk_{\mu_H}^\vee\) is not a log-Laplace transform of a positive measure on \(\R^{d-1}\times\R\).
Equivalently,
\[
  J^\vee(\mu_H)=\varnothing.
\]
\end{enumerate}
\end{proposition}

\begin{proof}
Let \(r>0\).
\begin{enumerate}[label=\textup{(\roman*)},ref={(\roman*)},labelsep=0.5em,leftmargin=*,widest={\vbox{\hbox{\romannumeral1}\hbox{\romannumeral2}}}]
\item
By the representation of \(k_\mu\) (\cref{lem:qvf-h-quantities}~\eqref{itm:qvf-h-cumulant}), we have
\[
  k_\mu(\theta,z)=\underbrace{-\log\cos z}_{h}
    +\underbrace{\left(-\log\left(1-\frac{q(\theta)}{\cos z}\right)\right)}_{g}.
\]
By the lemma on positive constant multiples (\cref{prop:qvf-scalars}), we have
\[
  e^{th}=(\cos z)^{-t}\in\mathcal L(\Theta_\mu)\qquad(t>0).
\]

First we prove \(rh\in\log\mathcal L(\Theta_\mu)\).
Substituting \(t=r\), we obtain
\[
  rh=rf_{\mathsf H}(z)\in\log\mathcal L(\Theta_\mu).
\]

Next we prove \(rg\in\mathcal L(\Theta_\mu)\).
Substituting \(t=1\), we have \(e^h=1/\cos z\in\mathcal L(\Theta_\mu)\).
By \(q\) of \cref{note:qvf-coordinate-exponentials} and closure under products, we have
\[
  qe^h=q(\theta)/\cos z\in\mathcal L(\Theta_\mu),\qquad 0\le qe^h<1.
\]
By the construction of \(-\log(1-u)\) (\cref{cor:qvf-laplace-consequences}~\ref{itm:qvf-log-series}) and closure under nonnegative linear combinations, we have
\[
  g=-\log(1-qe^h)\in\mathcal L(\Theta_\mu),\qquad rg\in\mathcal L(\Theta_\mu).
\]

Hence, by \(\log\mathcal L+\mathcal L=\log\mathcal L\), we have
\[
  rk_\mu=rh+rg\in\log\mathcal L(\Theta_\mu).
\]
\item
We prove \(r\notin J^\vee(\mu)\).
Suppose, for contradiction, that \(r\in J^\vee(\mu)\).
By \cref{note:qvf-membership-criterion}, we have
\[
  rk_\mu^\vee\in\log\mathcal L(M_{F(\mu)})
  \qquad\bigl(M_{F(\mu)}=(0,\infty)^{d-1}\times\R\bigr).
\]
Set \(\mathbf1:=(1,\ldots,1)\in\R^{d-1}\).
By \cref{lem:qvf-h-quantities}~\eqref{itm:qvf-h-dual} and \(f_{\mathsf H}^\vee(0)=0\), we have
\begin{align*}
  r k_\mu^\vee\bigl(\mathbf1,(1+|\mathbf1|)t\bigr)
    &=r k_\mu^\vee(\mathbf1,0)+rd\,f_{\mathsf H}^\vee(t)\\
    &\equiv rd\,f_{\mathsf H}^\vee(t)\pmod{\operatorname{Aff}(\R)}.
\end{align*}
Applying pullback under affine maps (\cref{lem:qvf-log-operations}~\ref{itm:qvf-log-affine-pullback}) with \(T(w)=(\mathbf1,(1+|\mathbf1|)w)\), \(rd\, f_{\mathsf H}^\vee\in\log\mathcal L(\R)\) would follow, contradicting the lemma on positive constant multiples (\cref{prop:qvf-scalars}).\qedhere
\end{enumerate}
\end{proof}

\section{The \texorpdfstring{\((NM\text{-}ga)_k\) type for \(0\leq k<d\)}{(NM-ga)k type for 0<=k<d}}
\label{sec:qvf-nm-k-less-than-d}

In this section and the next, we study the \((NM\text{-}ga)_k\) types.
The threshold for \(J^\vee(\mu)\) is \((d-1)/2\) for every \(k\), but the proofs of sufficiency differ for \(k<d\) and \(k=d\) (\cref{prop:qvf-nm-k-less-than-d-dual-set,prop:qvf-nm-k-equals-d-dual-set}).
In the case \(k<d\) treated here, we form a sum of \(d-1\) terms using the functions \(u_{\mathsf P}\) and \(u_{\mathsf N}\) from \cref{lem:qvf-scalar-logl}.
Their common correction term \(-\frac12\log s\) thus contributes \(-\frac{d-1}{2}\log s\) to the sum.

If \(k=0\) or \(n=d-k-1=0\), we take the sum over the corresponding coordinates to be \(0\).

\begin{setting}
\label{set:qvf-nm-k-less-than-d}
Let \(d\in\Z_{\ge1},\ k\in\{0,\ldots,d-1\}\) and set \(n:=d-k-1\).
We take the following measure \(\mu_k\) as a base measure.
\[
\begin{aligned}
  \mu:=\mu_k&:=\int_0^\infty\lambda_t\,\dd t
    \qquad\text{on }\R^k\times\R\times\R^n,\\
  &\quad\text{where}\enspace
    \lambda_t:=\mathsf P_t^{\otimes k}\otimes\delta_t\otimes\mathsf N_t^{\otimes n}
    \qquad(t>0).
\end{aligned}
\]
Here we omit \(\mathsf P_t^{\otimes k}\) if \(k=0\) and \(\mathsf N_t^{\otimes n}\) if \(n=0\).
\end{setting}

By \cref{note:qvf-nm-k-less-than-d-measurability}~\ref{itm:qvf-nm-family-measurable}, the mixture above defines a nonnegative measure \(\mu\).

\begin{note}
\label{note:qvf-nm-k-less-than-d-measurability}
\begin{enumerate}[label=\textup{(\roman*)},ref={(\roman*)},labelsep=0.5em,leftmargin=*,widest={\vbox{\hbox{\romannumeral1}\hbox{\romannumeral2}}}]
\item\label{itm:qvf-nm-family-transform}
For every \(t>0,\ (\theta,\sigma,\zeta)\in\R^k\times\R\times\R^n\),
by the formula of product measures and the Laplace transforms of \(\mathsf P_t\) and \(\mathsf N_t\),
we have
\[
  L_{\lambda_t}(\theta,\sigma,\zeta)=\exp\!\bigl(t(q(\theta)+\sigma+\|\zeta\|^2/2)\bigr).
\]
\item\label{itm:qvf-nm-family-measurable}
By \ref{itm:qvf-nm-family-transform},
for every \((\theta,\sigma,\zeta)\in\R^k\times\R\times\R^n\),
the map \(t\mapsto L_{\lambda_t}(\theta,\sigma,\zeta)\) is continuous.
By \cref{lem:qvf-laplace-family-measurability},
\((\lambda_t)_{t>0}\) is a kernel.
\end{enumerate}
\end{note}

For every \(k\ge1\),
let \(e_1,\dots,e_k\) denote the standard basis of \(\R^k\).
By the multinomial theorem,
we have
\[
  \sum_{j=0}^\infty\left(\sum_{i=1}^k\delta_{e_i}\right)^{*j}
  =\sum_{a\in(\Z_{\ge0})^k}\frac{|a|!}{a!}\,\delta_a.
\]

\begin{fact}[{\citet[\S2.2~(b), (2.2), (2.4), pp.~1833--1835]{Casalis1996}}]
\label{fact:qvf-nm-mixed-casalis}
Define a positive measure \(\nu\) on \((\Z_{\ge0})^k\times(0,\infty)\times\R^n\) by
\[
  \nu(\{a\},\dd t,\dd z):=\frac{|a|!}{a!}\,\dd\mathsf G_{|a|+1}(t)\,
    \dd\mathsf N_t^{\otimes n}(z)
    \qquad(a\in(\Z_{\ge0})^k).
\]
Here we omit \(\dd\mathsf N_t^{\otimes n}(z)\) if \(n=0\).
Then
\[
\begin{aligned}
  \Theta_\nu&=\{(\theta,\sigma,\zeta)\mid q(\theta)+\sigma+\tfrac12\|\zeta\|^2<0\},\\
  L_\nu(\theta,\sigma,\zeta)&=\bigl(-\sigma-\tfrac12\|\zeta\|^2-q(\theta)\bigr)^{-1}
    \qquad((\theta,\sigma,\zeta)\in\Theta_\nu),\\
  M_{F(\nu)}&=(\R_{>0})^{k+1}\times\R^n.
\end{aligned}
\]
\end{fact}

\begin{lemma}[{Basic properties of the \((NM\text{-}ga)_k\) type (\(0\le k<d\))}]
\label{lem:qvf-nm-k-less-than-d-quantities}
Set \(c(\sigma,\zeta):=-\sigma-\tfrac12\|\zeta\|^2\).
Then
we have
\begin{align}
  \Theta_\mu&=\{(\theta,\sigma,\zeta)\in\R^k\times\R\times\R^n\mid q(\theta)<c(\sigma,\zeta)\},\tag{i}\label{itm:qvf-nm-k-less-than-d-theta}\\
  k_\mu(\theta,\sigma,\zeta)&=-\log(c(\sigma,\zeta)-q(\theta))
  \qquad\bigl((\theta,\sigma,\zeta)\in \Theta_\mu\bigr),\tag{ii}\label{itm:qvf-nm-k-less-than-d-cumulant}\\
  M_{F(\mu)}&=(\R_{>0})^k\times\R_{>0}\times\R^n,\tag{iii}\label{itm:qvf-nm-k-less-than-d-mean}\\
  k_\mu^\vee(m,s,y)&=
    \sum_{i=1}^k s f_{\mathsf P}^\vee(m_i/s)
      +\sum_{j=1}^n s f_{\mathsf N}^\vee(y_j/s)\notag\\
  &\quad{}+f_{\mathsf G}^\vee(s)-1
  \qquad\bigl((m,s,y)\in M_{F(\mu)}\bigr).\tag{iv}\label{itm:qvf-nm-k-less-than-d-dual}
\end{align}
\end{lemma}

\begin{proof}
When \(k\ge1\), we have
\[
  \mathsf P_t^{\otimes k}(\{a\})\,\dd t
  =\frac{t^{|a|}}{a!}\,\dd t
  =\frac{|a|!}{a!}\,\dd\mathsf G_{|a|+1}(t),
\]
and when \(k=0\), we have \(\dd t=\dd\mathsf G_1(t)\ (t>0)\).
Hence \(\mu=\nu\).
By \cref{fact:qvf-nm-mixed-casalis}, we obtain \eqref{itm:qvf-nm-k-less-than-d-theta}--\eqref{itm:qvf-nm-k-less-than-d-mean}.
Direct calculation gives
\[
  (\nabla k_\mu)^{-1}(m,s,y)
  =\left(\left(\log\frac{m_i}{s}\right)_{i=1}^k,
    -\frac{1+|m|}{s}-\frac{\|y\|^2}{2s^2},\frac{y}{s}\right).
\]
Hence, by the definition of \(k_\mu^\vee\), \eqref{itm:qvf-nm-k-less-than-d-dual} holds.
\end{proof}

\subsection{Determination of \texorpdfstring{\(J(\mu)\)}{J(μ)}}

\begin{proposition}
\label{prop:qvf-nm-k-less-than-d-jorgensen}
For every \(r>0\),
\(rk_\mu\) is a log-Laplace transform of a positive measure on \(\R^k\times\R\times\R^n\).
Equivalently,
\[
  J(\mu)=\R_{>0}.
\]
\end{proposition}

\begin{proof}
Let \(r>0\).
We prove \(rk_\mu\in\log\mathcal L(\Theta_\mu)\).
By the representation of \(k_\mu\) (\cref{lem:qvf-nm-k-less-than-d-quantities}~\eqref{itm:qvf-nm-k-less-than-d-cumulant}), we have
\[
  k_\mu(\theta,\sigma,\zeta)=\underbrace{-\log c}_{h}
    +\underbrace{\bigl(-\log(1-q/c)\bigr)}_{g}
    \qquad(0\le q<c).
\]

\noindent\textbf{Claim.} \(e^{th}=c^{-t}\in\mathcal L(\Theta_\mu)\ (t>0)\).

\begingroup\renewcommand{\qedsymbol}{\ensuremath{\diamond}}\pushQED{\qed}
\noindent\textbf{Proof of the claim.}
By the lemma on positive constant multiples (\cref{prop:qvf-scalars}), we have
\[
  -tc=t\sigma+\sum_{j=1}^n tf_{\mathsf N}(\zeta_j)
  \equiv\sum_{j=1}^n tf_{\mathsf N}(\zeta_j)\in\log\mathcal L(\Theta_\mu)
  \pmod{\operatorname{Aff}(\Theta_\mu)}\quad(t>0).
\]
Since \(-c<0\), by the construction of \((-u)^{-r}\) (\cref{cor:qvf-laplace-consequences}~\ref{itm:qvf-gamma-composition}), we have \(c^{-t}\in\mathcal L(\Theta_\mu)\ (t>0)\).
\popQED\endgroup\par

First we prove \(rh\in\log\mathcal L(\Theta_\mu)\).
Substituting \(t=r\), we obtain
\[
  rh=-r\log c=\log(c^{-r})\in\log\mathcal L(\Theta_\mu).
\]

Next we prove \(rg\in\mathcal L(\Theta_\mu)\).
Substituting \(t=1\), we have \(e^h=1/c\in\mathcal L(\Theta_\mu)\).
By \(q\) of \cref{note:qvf-coordinate-exponentials} and closure under products, we have
\[
  qe^h=q/c\in\mathcal L(\Theta_\mu),\qquad 0\le qe^h<1.
\]
By the construction of \(-\log(1-u)\) (\cref{cor:qvf-laplace-consequences}~\ref{itm:qvf-log-series}) and closure under nonnegative linear combinations, we have
\[
  g=-\log(1-qe^h)\in\mathcal L(\Theta_\mu),\qquad rg\in\mathcal L(\Theta_\mu).
\]

Hence, by \(\log\mathcal L+\mathcal L=\log\mathcal L\), we have
\[
  rk_\mu=rh+rg\in\log\mathcal L(\Theta_\mu).\qedhere
\]
\end{proof}

\subsection{Determination of \texorpdfstring{\(J^\vee(\mu)\)}{J∨(μ)}}

\begin{proposition}
\label{prop:qvf-nm-k-less-than-d-dual-set}
For every \(r>0\),
\(rk_\mu^\vee\) is a log-Laplace transform of a positive measure on \(\R^k\times\R\times\R^n\) if and only if \(r\geq(d-1)/2\).
Equivalently,
\[
  J^\vee(\mu)
  =
  \left[\frac{d-1}{2},\infty\right)\cap\R_{>0}.
\]
\end{proposition}

\begin{note}
\label{note:qvf-nm-k-less-than-d-dual-criterion}
Let \(r>0\).
By \cref{note:qvf-membership-criterion} and \cref{prop:qvf-dual-candidate},
we have
\begin{align}
  r\in J^\vee(\mu)
  &\iff rk_\mu^\vee\in\log\mathcal L(M_{F(\mu)})
  \iff (rk_\mu)^\vee\in\log\mathcal L(rM_{F(\mu)}).\tag{i}\label{itm:qvf-nm-k-less-than-d-dual-characterization}
\end{align}
Here, by the representation of \(M_{F(\mu)}\) (\cref{lem:qvf-nm-k-less-than-d-quantities}~\eqref{itm:qvf-nm-k-less-than-d-mean}) and the representation of \(k_\mu^\vee\) (\cref{lem:qvf-nm-k-less-than-d-quantities}~\eqref{itm:qvf-nm-k-less-than-d-dual}),
we have
\begin{align}
  rM_{F(\mu)}&=(\R_{>0})^k\times\R_{>0}\times\R^n,\notag\\
  (rk_\mu)^\vee(m,s,y)&=rk_\mu^\vee\!\left(\frac mr,\frac sr,\frac yr\right)\notag\\
     &=f_{\mathsf P}^\vee(r)+\sum_{i=1}^k sf_{\mathsf P}^\vee(m_i/s)
       +\sum_{j=1}^n sf_{\mathsf N}^\vee(y_j/s)+r f_{\mathsf G}^\vee(s).\tag{ii}\label{itm:qvf-nm-k-less-than-d-scaled-dual}
\end{align}
\end{note}

\begin{proof}[{Proof of the necessity of \cref{prop:qvf-nm-k-less-than-d-dual-set}}]
Assuming \(r\in J^\vee(\mu)\), we show \(r\geq(d-1)/2\).
When \(d=1\), we have \(r>0=(d-1)/2\).
Next suppose \(d\ge2\).
By \cref{note:qvf-nm-k-less-than-d-dual-criterion}~\eqref{itm:qvf-nm-k-less-than-d-dual-characterization}, we have \((rk_\mu)^\vee\in\log\mathcal L(rM_{F(\mu)})\).
Let \(f:=(rk_\mu)^\vee,\ g:=\nabla^2 f\).
Using the coordinates \((m,s,y)\),
define \(v,Q\) by
\[
  v:=(\mathbf1,1,0),\qquad Q:=\operatorname{diag}(I_k,0,I_n).
\]
By the fourth-order moment condition (\cref{lem:qvf-fourth-order}) with \(p=sv,\ s>0\) and a direct calculation, we have
\[
  \setlength{\arraycolsep}{2.5pt}
  \begin{multlined}
  s^2\begin{pmatrix}
    g(v^{\otimes2}) & (\nabla g)(v\otimes Q)\\
    (\nabla g)(v\otimes Q) & (\nabla^2g)(Q^{\otimes2})+2\|Q\|_g^2
  \end{pmatrix}_{\!sv}\\
  =\begin{pmatrix}r&-(d-1)\\-(d-1)&2(d-1)+2k/s\end{pmatrix}\succeq0.
  \end{multlined}
\]
Hence
\[
  0\le r\left(2(d-1)+\frac{2k}{s}\right)-(d-1)^2
  =2(d-1)\left(r-\frac{d-1}{2}\right)+\frac{2rk}{s}.
\]
When \(r<(d-1)/2\), the right-hand side is negative for every sufficiently large \(s>0\).
By the nonnegativity of the determinant, we have \(r\ge(d-1)/2\).
\end{proof}

\begin{remark}\label{rem:qvf-radial-section}
In the proof of necessity, we consider the affine hyperplane \(\Sigma\) through \(v\) whose normal vector at that point is \(v\) with respect to the Hessian metric \(g=\nabla^2f\).
The tensor \(Q=(g_v\vert_{T_v\Sigma})^{-1}\) is the inverse of the induced metric at \(v\).
We use the same construction in the proof of necessity for \cref{prop:qvf-nm-k-equals-d-dual-set} in \cref{sec:qvf-nm-k-equals-d}.
In the two cases, \(\Sigma\) is given by \(s=1\) and \(|m|=1\), respectively.
\end{remark}

\begin{proof}[{Proof of the sufficiency of \cref{prop:qvf-nm-k-less-than-d-dual-set}}]
Assume \(r>0\) and \(r\geq(d-1)/2\).
We prove \((rk_\mu)^\vee\in\log\mathcal L(rM_{F(\mu)})\).
Set \(r_0:=(d-1)/2=(k+n)/2\).
By the representation of \((rk_\mu)^\vee\), we have
\[
  \begin{aligned}
  (rk_\mu)^\vee(m,s,y)&\equiv
  \underbrace{\sum_{i=1}^k u_{\mathsf P}(m_i,s)+\sum_{j=1}^n u_{\mathsf N}(y_j,s)}_{h}
  +\underbrace{(r-r_0)f_{\mathsf G}^\vee(s)}_{g}
  \\
  &\qquad\pmod{\operatorname{Aff}(rM_{F(\mu)})}.
  \end{aligned}
\]

First we prove \(h\in\log\mathcal L(rM_{F(\mu)})\).
By \(u_{\mathsf P}\in\log\mathcal L\) (\cref{lem:qvf-scalar-logl}~\eqref{itm:qvf-logl-poisson}) and \(u_{\mathsf N}\in\log\mathcal L\) (\cref{lem:qvf-scalar-logl}~\eqref{itm:qvf-logl-normal}), we have
\[
  h=\sum_{i=1}^k u_{\mathsf P}(m_i,s)+\sum_{j=1}^n u_{\mathsf N}(y_j,s)\in\log\mathcal L(rM_{F(\mu)}).
\]

Next we prove \(g\in\log\mathcal L(rM_{F(\mu)})\).
By the lemma on positive constant multiples (\cref{prop:qvf-scalars}) and \(0=\log 1\in\log\mathcal L(rM_{F(\mu)})\), we have
\[
  g=(r-r_0)f_{\mathsf G}^\vee(s)\in\log\mathcal L(rM_{F(\mu)})\qquad(r\ge r_0).
\]

Hence, by \(\log\mathcal L+\log\mathcal L=\log\mathcal L\), we have
\[
  (rk_\mu)^\vee\in\log\mathcal L(rM_{F(\mu)}).
\]
By \cref{note:qvf-nm-k-less-than-d-dual-criterion}~\eqref{itm:qvf-nm-k-less-than-d-dual-characterization}, we have
\[
  rk_\mu^\vee\in\log\mathcal L(M_{F(\mu)})
  \qquad\bigl(M_{F(\mu)}=(0,\infty)^k\times(0,\infty)\times\R^n\bigr).\qedhere
\]
\end{proof}

\section{The \texorpdfstring{\((NM\text{-}ga)_d\)}{(NM-ga)d} type}
\label{sec:qvf-nm-k-equals-d}

We now turn to the remaining case \(k=d\), which corresponds to the negative multinomial family.
We prove the necessity of the threshold condition for \(J^\vee(\mu)\) (\cref{prop:qvf-nm-k-equals-d-dual-set}) as in the preceding section (\cref{prop:qvf-nm-k-less-than-d-dual-set}).
For \(d\ge2\), the proof of sufficiency starts with the construction for \((d,r)=(2,1/2)\) (\cref{lem:qvf-nm-two-half}).

\begin{setting}
\label{set:qvf-nm-k-equals-d}
Let \(d\in\Z_{\geq1}\).
We take the following measure \(\mu_d\) as a base measure.
\[
  \mu:=\mu_d
  :=
  \sum_{a\in(\Z_{\geq0})^d}\frac{|a|!}{a!}\delta_a
  \qquad\text{on }\R^d.
\]
\end{setting}

\begin{fact}[{\citet[\S2.2~(b), pp.~1833--1834]{Casalis1996}}]
\label{fact:qvf-nm-pure-casalis}
We have
\[
\begin{aligned}
  \Theta_\mu&=\{\theta\in(\R^d)^\vee\mid q(\theta)<1\},\\
  L_\mu(\theta)&=\frac1{1-q(\theta)}\qquad(\theta\in\Theta_\mu),\\
  M_{F(\mu)}&=(\R_{>0})^d.
\end{aligned}
\]
\end{fact}

\begin{fact}[{\citet[Proposition~5.2~(2), proof, p.~210]{Letac1989}}]
\label{fact:qvf-nm-pure-inverse}
Set \(\psi_\mu:=(\nabla k_\mu)^{-1}\).
\[
\psi_\mu(m)=\left(\log\frac{m_i}{1+|m|}\right)_{i=1}^d,\qquad
  k_\mu(\psi_\mu(m))=\log(1+|m|)\quad(m\in M_{F(\mu)}).
\]
\end{fact}

\begin{lemma}[{Basic properties of the \((NM\text{-}ga)_d\) type}]
\label{lem:qvf-nm-k-equals-d-quantities}
We have
\begin{align}
  \Theta_\mu&=\left\{\theta\in(\R^d)^\vee\,\middle|\,q(\theta)<1\right\},\tag{i}\label{itm:qvf-nm-k-equals-d-theta}\\
  k_\mu(\theta)&=-\log(1-q(\theta))
  \qquad\bigl(\theta\in \Theta_\mu\bigr),\tag{ii}\label{itm:qvf-nm-k-equals-d-cumulant}\\
  M_{F(\mu)}&=(\R_{>0})^d,\tag{iii}\label{itm:qvf-nm-k-equals-d-mean}\\
  k_\mu^\vee(m)&=\sum_{i=1}^d f_{\mathsf P}^\vee(m_i)-f_{\mathsf P}^\vee(1+|m|)-1
  \qquad\bigl(m\in M_{F(\mu)}\bigr).\tag{iv}\label{itm:qvf-nm-k-equals-d-dual}
\end{align}
\end{lemma}

\begin{proof}
By \cref{fact:qvf-nm-pure-casalis}, we obtain \eqref{itm:qvf-nm-k-equals-d-theta}--\eqref{itm:qvf-nm-k-equals-d-mean}.
By \cref{fact:qvf-nm-pure-inverse}, \eqref{itm:qvf-nm-k-equals-d-dual} holds.
\end{proof}

\subsection{Determination of \texorpdfstring{\(J(\mu)\)}{J(μ)}}

\begin{proposition}
\label{prop:qvf-nm-k-equals-d-jorgensen}
For every \(r>0\),
\(rk_\mu\) is a log-Laplace transform of a positive measure on \(\R^d\).
Equivalently,
\[
  J(\mu)=\R_{>0}.
\]
\end{proposition}

\begin{proof}
Let \(r>0\).
We prove \(rk_\mu\in\log\mathcal L(\Theta_\mu)\).
By the representation of \(k_\mu\) (\cref{lem:qvf-nm-k-equals-d-quantities}~\eqref{itm:qvf-nm-k-equals-d-cumulant}), we have
\[
  k_\mu(\theta)=-\log(1-q(\theta)).
\]
By \(q\) of \cref{note:qvf-coordinate-exponentials}, we have \(q\in\mathcal L(\Theta_\mu),\ q<1\).
Hence, by the construction of \(-\log(1-u)\) (\cref{cor:qvf-laplace-consequences}~\ref{itm:qvf-log-series}), we have
\[
  k_\mu=-\log(1-q)\in\mathcal L(\Theta_\mu).
\]
Hence, by composition with the exponential function (\cref{cor:qvf-laplace-consequences}~\ref{itm:qvf-laplace-exponential}), we have
\[
  rk_\mu\in\log\mathcal L(\Theta_\mu).\qedhere
\]
\end{proof}

\subsection{Determination of \texorpdfstring{\(J^\vee(\mu)\)}{J∨(μ)}}
\label{subsec:qvf-nm-pure-dual}

\begin{proposition}
\label{prop:qvf-nm-k-equals-d-dual-set}
For every \(r>0\),
\(rk_\mu^\vee\) is a log-Laplace transform of a positive measure on \(\R^d\) if and only if \(r\geq(d-1)/2\).
Equivalently,
\[
  J^\vee(\mu)
  =
  \left[\frac{d-1}{2},\infty\right)\cap\R_{>0}.
\]
\end{proposition}

\begin{note}
\label{note:qvf-nm-k-equals-d-dual-criterion}
Let \(d\in\Z_{\ge1},\ r>0\).
By \cref{note:qvf-membership-criterion} and \cref{prop:qvf-dual-candidate},
we have
\begin{align}
  r\in J^\vee(\mu_d)
  &\iff rk_{\mu_d}^\vee\in\log\mathcal L(M_{F(\mu_d)})
  \iff (rk_{\mu_d})^\vee\in\log\mathcal L(rM_{F(\mu_d)}).\tag{i}\label{itm:qvf-nm-k-equals-d-dual-characterization}
\end{align}
Here, by the representation of \(M_{F(\mu)}\) (\cref{lem:qvf-nm-k-equals-d-quantities}~\eqref{itm:qvf-nm-k-equals-d-mean}) and the representation of \(k_\mu^\vee\) (\cref{lem:qvf-nm-k-equals-d-quantities}~\eqref{itm:qvf-nm-k-equals-d-dual}),
we have
\begin{align}
  rM_{F(\mu_d)}&=(\R_{>0})^d,\notag\\
  (rk_{\mu_d})^\vee(m)&=rk_{\mu_d}^\vee(m/r)
    =f_{\mathsf P}^\vee(r)+\sum_{i=1}^d f_{\mathsf P}^\vee(m_i)-f_{\mathsf P}^\vee(r+|m|).\tag{ii}\label{itm:qvf-nm-k-equals-d-scaled-dual}
\end{align}
\end{note}

For \(d\ge1\) and \(r>0\), set \(b_{d,r}:=(rk_{\mu_d})^\vee\).

\begin{proof}[{Proof of the necessity of \cref{prop:qvf-nm-k-equals-d-dual-set}}]
Assuming \(r\in J^\vee(\mu_d)\), we show \(r\geq(d-1)/2\).
When \(d=1\), we have \(r>0=(d-1)/2\).
Next suppose \(d\ge2\).
By \cref{note:qvf-nm-k-equals-d-dual-criterion}~\eqref{itm:qvf-nm-k-equals-d-dual-characterization}, we have \(b_{d,r}\in\log\mathcal L((0,\infty)^d)\).
Let \(f:=b_{d,r},\ g:=\nabla^2 f\).
Using the coordinates \(m=(m_1,\ldots,m_d)\),
define \(v,Q\) by
\[
  v:=\frac1d\mathbf1,\qquad Q:=\frac1d I_d-\frac1{d^2}\mathbf1\,{}^t\mathbf1.
\]
By the fourth-order moment condition (\cref{lem:qvf-fourth-order}) with \(p=sv,\ s>0\) and a direct calculation, we have
\[
  \setlength{\arraycolsep}{2.5pt}
  \begin{multlined}
  s^2\begin{pmatrix}
    g(v^{\otimes2}) & (\nabla g)(v\otimes Q)\\
    (\nabla g)(v\otimes Q) & (\nabla^2g)(Q^{\otimes2})+2\|Q\|_g^2
  \end{pmatrix}_{\!sv}\\
  =\begin{pmatrix}\frac{rs}{s+r}&-(d-1)\\[3pt]-(d-1)&2(d-1)+\frac{2(d-1)^2}{s}\end{pmatrix}\succeq0.
  \end{multlined}
\]
Hence
\begin{align*}
  0&\le\frac{s+r}{s}\left(\frac{rs}{s+r}
    \left(2(d-1)+\frac{2(d-1)^2}{s}\right)-(d-1)^2\right)\\
  &=2(d-1)\left(r-\frac{d-1}{2}\right)+\frac{r(d-1)^2}{s}.
\end{align*}
When \(r<(d-1)/2\), the right-hand side is negative for every sufficiently large \(s>0\).
By the nonnegativity of the determinant, we have \(r\ge(d-1)/2\).
\end{proof}

To prove sufficiency in \cref{prop:qvf-nm-k-equals-d-dual-set}, we show that \(b_{d,r}\in\log\mathcal L((0,\infty)^d)\) for every \(r>0\) satisfying \(r\geq(d-1)/2\).
For \(d=1\), we can apply the result on finite differences of \(f_{\mathsf P}^\vee\) (\cref{lem:qvf-scalar-logl}~\eqref{itm:qvf-poisson-difference}) directly.

\begin{lemma}
\label{lem:qvf-nm-one-dimensional}
For every \(r>0\),
we have
\[
  b_{1,r}\in\log\mathcal L(M_{F(\mu_1)})\qquad(M_{F(\mu_1)}=(0,\infty)).
\]
\end{lemma}

\begin{proof}
By the representation of \(b_{d,r}\), we have
\begin{align*}
  b_{1,r}(x)&=f_{\mathsf P}^\vee(x)-f_{\mathsf P}^\vee(x+r)+f_{\mathsf P}^\vee(r)\\
    &\equiv f_{\mathsf P}^\vee(x)-f_{\mathsf P}^\vee(x+r)\pmod{\operatorname{Aff}((0,\infty))}.
\end{align*}
Hence, by the finite difference of \(f_{\mathsf P}^\vee\) (\cref{lem:qvf-scalar-logl}~\eqref{itm:qvf-poisson-difference}), we have \(b_{1,r}\in\log\mathcal L((0,\infty))\).
\end{proof}

For \(d\geq2,\ r\geq(d-1)/2\), we construct a positive measure with Laplace transform \(e^{b_{d,r}}\) in two steps.
\[
  \left(2,\frac12\right)
  \longmapsto \left(d,\frac{d-1}{2}\right)
  \longmapsto (d,r).
\]
For the first arrow, we apply \cref{lem:qvf-nm-k-equals-d-dimension-raising} \(d-2\) times.
For the second, we apply \cref{lem:qvf-nm-k-equals-d-parameter-raising} with \(\delta=r-(d-1)/2\).
The following lemma provides the starting point.

\begin{lemma}
\label{lem:qvf-nm-two-half}
We have
\[
  b_{2,1/2}\in\log\mathcal L(M_{F(\mu_2)})
  \qquad\bigl(M_{F(\mu_2)}=(0,\infty)^2\bigr).
\]
\end{lemma}
We defer the proof of this lemma to Section~\ref{subsec:qvf-nm-two-half-construction}.

\begin{lemma}
\label{lem:qvf-nm-k-equals-d-parameter-raising}
Let \(d\in\Z_{\ge1},\ r>0,\ \delta\ge0\).
We have
\[
  b_{d,r}\in\log\mathcal L(M_{F(\mu_d)})\quad\Longrightarrow\quad
  b_{d,r+\delta}\in\log\mathcal L(M_{F(\mu_d)})
  \quad\bigl(M_{F(\mu_d)}=(0,\infty)^d\bigr).
\]
\end{lemma}

\begin{proof}
Assume \(b_{d,r}\in\log\mathcal L((0,\infty)^d)\).
When \(\delta=0\), we have \(b_{d,r+\delta}=b_{d,r}\in\log\mathcal L((0,\infty)^d)\).
Next suppose \(\delta>0\).
By the representation of \(b_{d,r}\), we have
\[
  \begin{multlined}
  b_{d,r+\delta}(m)\equiv\underbrace{b_{d,r}(m)}_{h}
    +\underbrace{\bigl(f_{\mathsf P}^\vee(r+|m|)-f_{\mathsf P}^\vee(r+|m|+\delta)\bigr)}_{g}
    \\
    \pmod{\operatorname{Aff}((0,\infty)^d)}.
  \end{multlined}
\]

First we prove \(h\in\log\mathcal L((0,\infty)^d)\).
By an assumption, we have
\[
  h=b_{d,r}\in\log\mathcal L((0,\infty)^d).
\]

Next we prove \(g\in\log\mathcal L((0,\infty)^d)\).
By the finite difference of \(f_{\mathsf P}^\vee\) (\cref{lem:qvf-scalar-logl}~\eqref{itm:qvf-poisson-difference}) and pullback under affine maps (\cref{lem:qvf-log-operations}~\ref{itm:qvf-log-affine-pullback}) with \(T(m)=r+|m|\), we have
\[
  g=f_{\mathsf P}^\vee(r+|m|)-f_{\mathsf P}^\vee(r+|m|+\delta)\in\log\mathcal L((0,\infty)^d).
\]

Hence, by \(\log\mathcal L+\log\mathcal L=\log\mathcal L\), we have
\[
  b_{d,r+\delta}\in\log\mathcal L((0,\infty)^d).\qedhere
\]
\end{proof}

\begin{lemma}
\label{lem:qvf-nm-k-equals-d-dimension-raising}
Let \(d\in\Z_{\ge1},\ r>0\).
We have
\[
  \begin{gathered}
    b_{d,r}\in\log\mathcal L(M_{F(\mu_d)})\quad\Longrightarrow\quad
    b_{d+1,r+1/2}\in\log\mathcal L(M_{F(\mu_{d+1})})\\
    \bigl(M_{F(\mu_d)}=(0,\infty)^d,\quad M_{F(\mu_{d+1})}=(0,\infty)^{d+1}\bigr).
  \end{gathered}
\]
\end{lemma}

\begin{proof}
Assume \(b_{d,r}\in\log\mathcal L((0,\infty)^d)\).
By the representation of \(b_{d,r}\), we have
\[
  b_{d+1,r+1/2}(m,w)\equiv\underbrace{b_{d,r}(m)}_{h}
    +\underbrace{b_{2,1/2}(r+|m|,w)}_{g}
    \pmod{\operatorname{Aff}((0,\infty)^{d+1})}.
\]

First we prove \(h\in\log\mathcal L((0,\infty)^{d+1})\).
By an assumption and pullback under affine maps (\cref{lem:qvf-log-operations}~\ref{itm:qvf-log-affine-pullback}) with \(T(m,w)=m\), we have
\[
  h=b_{d,r}(m)\in\log\mathcal L((0,\infty)^{d+1}).
\]

Next we prove \(g\in\log\mathcal L((0,\infty)^{d+1})\).
By \cref{lem:qvf-nm-two-half} and pullback under affine maps (\cref{lem:qvf-log-operations}~\ref{itm:qvf-log-affine-pullback}) with \(T(m,w)=(r+|m|,w)\), we have
\[
  g=b_{2,1/2}(r+|m|,w)\in\log\mathcal L((0,\infty)^{d+1}).
\]

Hence, by \(\log\mathcal L+\log\mathcal L=\log\mathcal L\), we have
\[
  b_{d+1,r+1/2}\in\log\mathcal L((0,\infty)^{d+1}).\qedhere
\]
\end{proof}

\begin{proof}[{Proof of the sufficiency of \cref{prop:qvf-nm-k-equals-d-dual-set}}]
Assume \(r>0\) and \(r\geq(d-1)/2\).

We prove \(b_{d,r}\in\log\mathcal L(M_{F(\mu_d)})\).

Suppose \(d=1\).
By \cref{lem:qvf-nm-one-dimensional}, we have \(b_{1,r}\in\log\mathcal L(M_{F(\mu_1)})\).

Next suppose \(d\geq2\).
By \cref{lem:qvf-nm-k-equals-d-parameter-raising}, it suffices to prove \(b_{d,(d-1)/2}\in\log\mathcal L(M_{F(\mu_d)})\).
By \(d-2\) applications of \cref{lem:qvf-nm-k-equals-d-dimension-raising}, for this it suffices to prove \(b_{2,1/2}\in\log\mathcal L(M_{F(\mu_2)})\).
This follows from \cref{lem:qvf-nm-two-half}.

By \cref{note:qvf-nm-k-equals-d-dual-criterion}~\eqref{itm:qvf-nm-k-equals-d-dual-characterization}, we have
\[
  rk_{\mu_d}^\vee\in\log\mathcal L(M_{F(\mu_d)}).\qedhere
\]
\end{proof}

\subsection{Construction for \texorpdfstring{\((d,r)=(2,1/2)\)}{(d,r)=(2,1/2)}}
\label{subsec:qvf-nm-two-half-construction}

In this subsection, we represent \(e^{b_{2,1/2}}\) as the Laplace transform of a nonnegative measure (\cref{lem:qvf-nm-two-half}).
To this end, we write
\[
  b_{2,1/2}\equiv\log f+g
  \pmod{\operatorname{Aff}((0,\infty)^2)},
\]
where \(f\) is defined in terms of the beta function and \(g\) in terms of the Stirling remainder (\cref{set:qvf-stirling-remainder}).

\begin{setting}
\label{set:qvf-components}
Set \(D:=(0,\infty)^2\).
For every \((a,b)\in D\),
set \(u:=a+1/2\), \(v:=b+1/2\), and \(w:=u+v\).
Define functions \(f,g_1,g_2,g_\Delta,g\colon D\to\R\) by
\[
\begin{aligned}
  f(a,b)&:=\operatorname{Beta}(u,v),\\
  g_1(a,b)&:=\frac1u f_{\mathrm{St}}(u),\quad
  g_2(a,b):=\frac1v f_{\mathrm{St}}(v),\quad
  g_\Delta(a,b):=\frac1w f_{\mathrm{St}}(w),\\
  g(a,b)&:=g_1(a,b)+g_2(a,b)-g_\Delta(a,b).
\end{aligned}
\]
\end{setting}

\begin{remark}
We have \(g\notin\log\mathcal L(D)\).
This can be seen by comparing the representing measures of \(e^{g_1+g_2}\) and \(e^{g_\Delta}\) at the origin and on the rest of the diagonal (see the proof of \cref{lem:qvf-stirling-remainder}).
\end{remark}

We therefore expand \(fe^g\) in powers of \(g\) and separate the even and odd terms.
Up to positive constant factors, the even terms are \(f\) times powers of \(g^2\), and the odd terms are \(fg\) times powers of \(g^2\).
It therefore suffices to find Laplace transform representations for \(f,fg,g^2\) (\cref{lem:qvf-component-transforms}).

\begin{proof}[{Proof of \cref{lem:qvf-nm-two-half}}]
Using the functions \(f,g\) from \cref{set:qvf-components},
by the representation of \(b_{d,r}\) and the definition of \(f_{\mathrm{St}}\) (\cref{set:qvf-stirling-remainder}), we have
\begin{align*}
  b_{2,1/2}(a,b)
  &=f_{\mathsf P}^\vee(1/2)+f_{\mathsf P}^\vee(a)+f_{\mathsf P}^\vee(b)-f_{\mathsf P}^\vee(a+b+1/2)\\
  &=f_{\mathsf P}^\vee(1/2)-\tfrac12\log(2\pi)
    +\log\frac{\Gamma(u)\Gamma(v)}{\Gamma(w)}+g_1+g_2-g_\Delta\\
\intertext{Since \(\Gamma(u)\Gamma(v)/\Gamma(w)=\operatorname{Beta}(u,v)\) by \cref{fact:qvf-euler-beta}, we obtain}
  &\equiv\underbrace{\log\operatorname{Beta}(u,v)}_{h=\log f}
    +\underbrace{(g_1+g_2-g_\Delta)}_{g}
    \pmod{\operatorname{Aff}(D)}.
\end{align*}
By the definition of \(\log\mathcal L(D)\), it suffices to prove \(e^{h+g}=fe^g\in\mathcal L(D)\).
By \cref{lem:qvf-component-transforms} below, we have \(f,fg,g^2\in\mathcal L(D)\).
By closure under products and closure under countable sums, we have
\begin{align*}
  fe^g&=\sum_{n=0}^\infty\frac{fg^n}{n!}\\
  &=\sum_{j=0}^\infty\frac{f(g^2)^j}{(2j)!}
    +\sum_{j=0}^\infty\frac{(fg)(g^2)^j}{(2j+1)!}\in\mathcal L(D).\qedhere
\end{align*}
\end{proof}

\begin{lemma}
\label{lem:qvf-component-transforms}
We have
\[
  f,\quad fg,\quad g^2\in\mathcal L(D).
\]
\end{lemma}

\begin{proof}
First we prove \(f\in\mathcal L(D)\).
By \(I_{\log(1+f_{\mathsf P})}\) of \cref{set:qvf-basic-integrals}, we have
\[
  I_{\log(1+f_{\mathsf P})}(x,s)=\operatorname{Beta}(x,s-x)\in\mathcal L(\{(x,s):0<x<s\}).
\]
Applying pullback under affine maps (\cref{lem:qvf-laplace-operations}~\ref{itm:qvf-laplace-affine-pullback}) with \(T(a,b)=(a+1/2,a+b+1)=(u,w)\), we have
\[
  f(a,b)=\operatorname{Beta}(u,v)=I_{\log(1+f_{\mathsf P})}(u,w)\in\mathcal L(D).
\]

Next we prove \(fg\in\mathcal L(D)\).
By \(g=g_1+g_2-g_\Delta\), we have
\[
  fg=fg_2+f(g_1-g_\Delta).
\]

\noindent\textbf{Claim~1.} \(g_1,\ g_2,\ g_\Delta\in\mathcal L(D)\).

\begingroup\renewcommand{\qedsymbol}{\ensuremath{\diamond}}\pushQED{\qed}
\noindent\textbf{Proof of Claim~1.}
By the construction of \(1/x\) (\cref{note:qvf-reciprocal}) and the basic properties of \(f_{\mathrm{St}}\) (\cref{lem:qvf-stirling-remainder}), we have
\[
  1/x,\ f_{\mathrm{St}}(x)\in\mathcal L((1/2,\infty)).
\]
By closure under products, we have \(f_{\mathrm{St}}(x)/x\in\mathcal L((1/2,\infty))\).
Applying pullback under affine maps (\cref{lem:qvf-laplace-operations}~\ref{itm:qvf-laplace-affine-pullback}) with \(T(a,b)=u,v,w\), we have
\[
  g_1=\frac{f_{\mathrm{St}}(u)}{u},\qquad
  g_2=\frac{f_{\mathrm{St}}(v)}{v},\qquad
  g_\Delta=\frac{f_{\mathrm{St}}(w)}{w}\in\mathcal L(D).\qedhere
\]
\popQED\endgroup\par

\noindent\textbf{Claim~2.} \(f(g_1-g_\Delta)\in\mathcal L(D)\).

\begingroup\renewcommand{\qedsymbol}{\ensuremath{\diamond}}\pushQED{\qed}
\noindent\textbf{Proof of Claim~2.}
By \cref{fact:qvf-euler-beta} and \(\Gamma(x+1)=x\Gamma(x)\ (x>0)\), we have
\[
  f(a,b+1)=\operatorname{Beta}(u,v+1)
    =\frac{v}{u+v}\operatorname{Beta}(u,v)=\frac vw f(a,b).
\]
By \(w-u=v\) and \(f(a,b+1)=\frac vw f(a,b)\), we have
\begin{align*}
  f(a,b)(g_1-g_\Delta)
    &=f(a,b)\left(\frac{f_{\mathrm{St}}(u)}u-\frac{f_{\mathrm{St}}(w)}w\right)\\
    &=f(a,b)\Biggl(\left(\frac{f_{\mathrm{St}}(u)}u-\frac{f_{\mathrm{St}}(u)}w\right)
                 +\left(\frac{f_{\mathrm{St}}(u)}w-\frac{f_{\mathrm{St}}(w)}w\right)\Biggr)\\
    &=f(a,b)\frac vw\left(\frac{f_{\mathrm{St}}(u)}u
                 +\frac{f_{\mathrm{St}}(u)-f_{\mathrm{St}}(w)}{w-u}\right)\\
    &=f(a,b)\frac vw\bigl(g_1+(-Df_{\mathrm{St}})(u,w)\bigr)\\
    &=f(a,b+1)\bigl(g_1+(-Df_{\mathrm{St}})(u,w)\bigr).
\end{align*}
By pullback under affine maps and the basic properties of \(f_{\mathrm{St}}\) (\cref{lem:qvf-stirling-remainder}), we have \(f(a,b+1),\ (-Df_{\mathrm{St}})(u,w)\in\mathcal L(D)\).
Hence, by closure under nonnegative linear combinations and closure under products, we have \(f(g_1-g_\Delta)\in\mathcal L(D)\).
\popQED\endgroup\par
By Claim~1 and closure under products, we have \(fg_2\in\mathcal L(D)\).
By Claim~2 and closure under nonnegative linear combinations, we have
\[
  fg=fg_2+f(g_1-g_\Delta)\in\mathcal L(D).
\]

Finally, we prove \(g^2\in\mathcal L(D)\).
By \(g=g_1+g_2-g_\Delta\), we have
\[
  g^2=g_1^2+g_2^2+g_\Delta^2+2\bigl(g_1g_2-(g_1+g_2)g_\Delta\bigr).
\]
By Claim~1 and closure under products, we have \(g_1^2,\ g_2^2,\ g_\Delta^2\in\mathcal L(D)\).

\noindent\textbf{Claim~3.} \(g_1g_2-(g_1+g_2)g_\Delta\in\mathcal L(D)\).

\begingroup\renewcommand{\qedsymbol}{\ensuremath{\diamond}}\pushQED{\qed}
\noindent\textbf{Proof of Claim~3.}
\begin{align*}
  g_1g_2-(g_1+g_2)g_\Delta
    &=\frac{f_{\mathrm{St}}(u)f_{\mathrm{St}}(v)}{uv}
      -\frac{f_{\mathrm{St}}(u)f_{\mathrm{St}}(w)}{uw}
      -\frac{f_{\mathrm{St}}(v)f_{\mathrm{St}}(w)}{vw}\\
    &=\frac1{uvw}\bigl(wf_{\mathrm{St}}(u)f_{\mathrm{St}}(v)
      -vf_{\mathrm{St}}(u)f_{\mathrm{St}}(w)-uf_{\mathrm{St}}(v)f_{\mathrm{St}}(w)\bigr)\\
\intertext{By \(w=u+v\), we obtain}
    &=\frac1{uvw}\Bigl(vf_{\mathrm{St}}(u)\bigl(f_{\mathrm{St}}(v)-f_{\mathrm{St}}(w)\bigr)\\
    &\qquad\qquad{}+uf_{\mathrm{St}}(v)\bigl(f_{\mathrm{St}}(u)-f_{\mathrm{St}}(w)\bigr)\Bigr)\\
    &=\frac1w\left(f_{\mathrm{St}}(u)\frac{f_{\mathrm{St}}(v)-f_{\mathrm{St}}(w)}{u}
                 +f_{\mathrm{St}}(v)\frac{f_{\mathrm{St}}(u)-f_{\mathrm{St}}(w)}{v}\right)\\
    &=\frac1w\left(f_{\mathrm{St}}(u)\frac{f_{\mathrm{St}}(v)-f_{\mathrm{St}}(w)}{w-v}
                 +f_{\mathrm{St}}(v)\frac{f_{\mathrm{St}}(u)-f_{\mathrm{St}}(w)}{w-u}\right)\\
    &=\frac1w\Bigl(f_{\mathrm{St}}(u)(-Df_{\mathrm{St}})(v,w)
                 +f_{\mathrm{St}}(v)(-Df_{\mathrm{St}})(u,w)\Bigr).
\end{align*}
By the construction of \(1/x\) (\cref{note:qvf-reciprocal}) and pullback under affine maps, we have \(1/w\in\mathcal L(D)\).
By the basic properties of \(f_{\mathrm{St}}\) (\cref{lem:qvf-stirling-remainder}) and pullback under affine maps, we have
\[
  f_{\mathrm{St}}(u),\ f_{\mathrm{St}}(v),\
  (-Df_{\mathrm{St}})(v,w),\ (-Df_{\mathrm{St}})(u,w)\in\mathcal L(D).
\]
By closure under nonnegative linear combinations and closure under products, we have \(g_1g_2-(g_1+g_2)g_\Delta\in\mathcal L(D)\).
\popQED\endgroup\par
By Claim~3 and closure under nonnegative linear combinations, we have
\[
  g^2=g_1^2+g_2^2+g_\Delta^2+2\bigl(g_1g_2-(g_1+g_2)g_\Delta\bigr)\in\mathcal L(D).\qedhere
\]
\end{proof}

\begin{remark}\label{rem:qvf-letac-nonexistence}
In our notation, \citet[\S~7.3]{Letac2022} asserted that \(1\notin J^\vee(\mu)\) for the \((NM\text{-}ga)_k\) type with \(k>0\).
However, Theorem~\ref{thm:qvf-classification} shows that \(1\in J^\vee(\mu)\) for \(d=2,3\) and \(1\leq k\leq d\).
In fact, the determinant of the matrix in~(34) of \citet[p.~19]{Letac2022} is positive for both choices of \(m\) and \(m'\) considered there.
\end{remark}

\appendix
\section{Supplementary results on special functions and Laplace transforms}
\label{sec:qvf-special-functions}

We first collect formulas for special functions and probability distributions (\cref{fact:qvf-euler-beta,fact:qvf-ghs-density-mgf}).
We then review results on the convergence of probability measures and the measurability of families of measures (\cref{fact:qvf-mgf-continuity}--\cref{lem:qvf-laplace-family-measurability}).
Finally, we discuss the maximal domain of real analyticity of a Laplace transform and criteria for Laplace transform representations (\cref{fact:qvf-laplace-maximality}--\cref{lem:qvf-all-moments}).

\begin{fact}[{Euler's beta integral, \citet[Equation~(5.12.1), p.~142]{AskeyRoy2010}}]
\label{fact:qvf-euler-beta}
Let \(\alpha,\beta>0\).
We have
\[
  \int_0^1u^{\alpha-1}(1-u)^{\beta-1}\dd u
  =
  \operatorname{Beta}(\alpha,\beta)
  =\frac{\Gamma(\alpha)\Gamma(\beta)}{\Gamma(\alpha+\beta)}.
\]
\end{fact}

\begin{fact}[{Density and moment generating function of the distribution \(P_\rho\) in \(\text{NEF-GHS}\), \citet[Equation~(3.2), p.~28, and \S~3.2, p.~29]{Fischer2014}}]
\label{fact:qvf-ghs-density-mgf}
Let \(\rho>0\).
Let \(P_\rho\) be a distribution in \(\text{NEF-GHS}\) such that the mean of \(P_\rho\) is \(0\), the scale parameter of \(P_\rho\) is \(1\), and the shape parameter of \(P_\rho\) is \(\rho\).
Let \(f(\cdot;\rho)\) denote the density of \(P_\rho\) and \(m\) denote the moment generating function of \(P_\rho\).
We have
\[
\begin{aligned}
  f(x;\rho)&=\frac{2^{\rho-2}}{\pi\Gamma(\rho)}
    \left|\Gamma\left(\frac{\rho}{2}+i\frac{x}{2}\right)\right|^2
    &&(x\in\R),\\
  m(t)&=\left(\frac{1}{\cos t}\right)^\rho
    &&(|t|<\pi/2).
\end{aligned}
\]
\end{fact}

\begin{fact}[{Continuity theorem of moment generating functions, \citet[\S~30, p.~390, \textit{Moment Generating Functions}]{billingsleyProbabilityMeasure1995}}]
\label{fact:qvf-mgf-continuity}
Let \(P_n,P\) be probability measures on \(\R\) and \(\varepsilon>0\).
If \([-\varepsilon,\varepsilon]\subset\operatorname{dom}L_P\cap\bigcap_n\operatorname{dom}L_{P_n}\),
we have
\[
  L_{P_n}(s)\longrightarrow L_P(s)\quad (|s|\le\varepsilon)
  \qquad\implies\qquad P_n\xrightarrow{\mathrm w} P.
\]
\end{fact}

\begin{fact}[{Cramér--Wold, \citet[Theorem~29.4, p.~383]{billingsleyProbabilityMeasure1995}}]
\label{fact:qvf-cramer-wold}
Let \(P_n,P\) be probability measures on \(\R^d\).
For every \(a\in\R^d\),
set \(\pi_a(y):=\langle a,y\rangle\).
We have
\[
  P_n\xrightarrow{\mathrm w} P
  \quad\iff\quad
  (\pi_a)_\#P_n\xrightarrow{\mathrm w}(\pi_a)_\#P\quad(a\in\R^d).
\]
\end{fact}

\begin{fact}[{\citet[Vol.~II, Proposition~8.9.8, p.~215]{Bogachev2007}}]
\label{fact:qvf-borel-integral-on-measures}
Let \(X\) be a completely regular space.
Let \(M_t(X)\) denote the space of finite signed Radon measures on \(X\) and \(\tau_{\mathrm w}\) denote the weak topology on \(M_t(X)\).
Let \(f\colon X\to\R\) be a bounded Borel function.
The map \((M_t(X),\tau_{\mathrm w})\to\R,\ \mu\mapsto\int_X f\,\dd\mu\) is Borel measurable.
In particular, note that the finite-dimensional real vector space \(E\) is a completely regular space in the usual topology and all Borel probability measures on \(E\) are Radon measures.
\end{fact}

\begin{lemma}
\label{lem:qvf-laplace-family-measurability}
Let \(\Omega\subset\R\) and set \(\mathcal B(\Omega):=\{\Omega\cap B:B\in\mathcal B(\R)\}\).
Let \(E\) be a finite-dimensional real vector space, \((\mu_t)_{t\in \Omega}\) be a family of positive measures on \(E\), and \(\varnothing\ne D\subset\bigcap_{t\in \Omega}\operatorname{dom}L_{\mu_t}\) be an open set.
If for every \(x\in D\), the map \(\Omega\to\R,\ t\mapsto L_{\mu_t}(x)\) is continuous,
\((\mu_t)_{t\in \Omega}\) is a kernel.
\end{lemma}

\begin{proof}
By exponential tilting and normalization, we may assume without loss of generality that
\[
  0\in D,\qquad \mu_t(E)=1\quad(t\in\Omega).
\]
Let \(t_n\to t\ (t_n,t\in\Omega)\).
We prove \(\mu_{t_n}\xrightarrow{\mathrm w}\mu_t\).
By \cref{fact:qvf-cramer-wold}, it suffices to prove \((\pi_a)_\#\mu_{t_n}\xrightarrow{\mathrm w}(\pi_a)_\#\mu_t\ (a\in E^\vee)\).
Fix \(a\in E^\vee\).
By \(0\in\operatorname{Int}D\), we can choose a positive number \(\varepsilon\) satisfying \(sa\in D\ (|s|\le\varepsilon)\).
By an assumption, we have
\[
  L_{(\pi_a)_\#\mu_{t_n}}(s)=L_{\mu_{t_n}}(sa)
  \longrightarrow L_{\mu_t}(sa)=L_{(\pi_a)_\#\mu_t}(s)
  \qquad(|s|\le\varepsilon).
\]
By \cref{fact:qvf-mgf-continuity}, we have \((\pi_a)_\#\mu_{t_n}\xrightarrow{\mathrm w}(\pi_a)_\#\mu_t\).
For \(B\in\mathcal B(E)\), by \cref{fact:qvf-borel-integral-on-measures}, the map \(t\mapsto\mu_t(B)=\int_E\mathbf1_B\,\dd\mu_t\) is Borel measurable.
\end{proof}

\begin{fact}[{\citet[Proposition~39]{Yahata2026}}]
\label{fact:qvf-laplace-maximality}
Let \(\mu\) be a positive measure on \(\R^d\) satisfying \(\Theta_\mu\ne\varnothing\).
\(L_\mu\vert_{\Theta_\mu}\) is real analytic.
Also, for every connected open set \(U\supset\Theta_\mu\),
\[
f\vert_{\Theta_\mu}=L_\mu\vert_{\Theta_\mu}\implies U=\Theta_\mu\quad(f\in C^\omega(U)).
\]
\end{fact}

\begin{definition}[{\citet[Definitions~7.1--7.2, pp.~29--30]{glocknerPositiveDefiniteFunctions2003}}]
\label{def:qvf-positive-definite-kernel}
Let \(X\) be a set and \(K\colon X\times X\to\R\) be a symmetric function.
We call \(K\) a \term{positive definite kernel} if
\(\bigl[K(x_i,x_j)\bigr]_{i,j=1}^N\succeq0\) whenever \(N\ge1,\ x_1,\ldots,x_N\in X\).
\end{definition}

\begin{fact}[{\citet[Proposition~18.7, pp.~84--85]{glocknerPositiveDefiniteFunctions2003}}]
\label{fact:qvf-glockner}
Let \(\varnothing\ne D\subset\R^d\) be an open convex set and \(L\in C(D)\).
Define a map \(K\) by
\[
  K\colon D\times D\to\R,\qquad (x,y)\longmapsto L((x+y)/2).
\]
Then
we have
\[
  L\in\mathcal L(D)\quad\iff\quad
K\text{ is a positive definite kernel}.
\]
If \(L\in\mathcal L(D)\),
the representing measure is unique.
\end{fact}

\begin{lemma}
\label{lem:qvf-all-moments}
Let \(\varnothing\ne D\subset\R^d\) be an open convex set.
We have
\[
  \bigcap_{m\ge0}\mathcal M_m(D)\subset\log\mathcal L(D).
\]
\end{lemma}
\begin{proof}
Let \(f\in\bigcap_{m\ge0}\mathcal M_m(D),\ L:=e^f\).
By the definition of \(\mathcal M_m(D)\), we have \(L\in C^\infty(D)\).
Using the notation \(\mathcal B_x\) from \cref{note:qvf-three-conditions}~\ref{itm:qvf-moment-psd},
we have
\[
  \mathcal B_x(P,P)=P(\partial)^2 L(x)\ge0
  \qquad(x\in D,\ m\ge0,\ P\in\R[\xi_1,\ldots,\xi_d]_{\le m}).
\]
By the Cauchy--Schwarz inequality, we have
\[
  |\mathcal B_x(P,Q)|^2\le\mathcal B_x(P,P)\mathcal B_x(Q,Q)
  \qquad(P,Q\in\R[\xi_1,\ldots,\xi_d]).
\]
For \(v\in\R^d\), set \(\partial_v:=\sum_{i=1}^d v_i\partial_i\).
Fix \(p\in D\).
Since \(D\) is an open set, we can choose a positive number \(R>0\) satisfying \(\operatorname{Cl}B(p,2R)\subset D\).
Set \(A:=\max_{\operatorname{Cl}B(p,2R)} L\).
We prove \(L(p+h)=\sum_{j=0}^\infty\partial_h^j L(p)/j!\ (\|h\|<R/2)\).
For \(x\in D,\ \|v\|=1,\ j\ge0\), applying the Cauchy--Schwarz inequality to \(P=1,\ Q(\xi)=\langle v,\xi\rangle^j\), we have
\[
  \partial_v^{2j}L(x)\ge0,\qquad
  |\partial_v^jL(x)|^2\le L(x)\,\partial_v^{2j}L(x).
\]
For \(x\in B(p,R),\ \|v\|=1\), set \(g(t):=\tfrac12\bigl(L(x+tv)+L(x-tv)\bigr)\ (|t|\le R)\).
Then
\[
  g^{(2k+1)}(0)=0,\qquad g^{(2k)}(0)=\partial_v^{2k}L(x)\qquad(k\ge0).
\]
By Taylor's theorem and \(g^{(2n+2)}\ge0\), we have
\[
  A\ge g(R)\ge\sum_{k=0}^n\frac{R^{2k}}{(2k)!}\partial_v^{2k}L(x)
  \ge\frac{R^{2n}}{(2n)!}\partial_v^{2n}L(x)\qquad(n\ge0).
\]
Hence
\[
  \partial_v^{2j}L(x)\le A(2j)!\,R^{-2j},\qquad
  |\partial_v^j L(x)|\le A\sqrt{(2j)!}\,R^{-j}\le A j!(2/R)^j.
\]
For \(\|h\|<R/2\), applying Taylor's theorem with the Lagrange remainder to \(t\mapsto L(p+th)\), we have
\[
  \left|L(p+h)-\sum_{j=0}^{n-1}\frac{\partial_h^j L(p)}{j!}\right|
  \le A\left(\frac{2\|h\|}{R}\right)^n\longrightarrow0.
\]
Next, set \(U_p:=B(p,R/2)\).
We prove the positive definiteness of \(U_p\times U_p\ni(x,y)\mapsto L((x+y)/2)\).
For \(x,y\in U_p\), set \(u:=x-p\) and \(v:=y-p\).
Applying the Cauchy--Schwarz inequality to \(P(\xi)=\langle u,\xi\rangle^j,\ Q(\xi)=\langle v,\xi\rangle^k\), we have
\[
  |\partial_u^j\partial_v^k L(p)|^2
  \le\partial_u^{2j}L(p)\,\partial_v^{2k}L(p)\qquad(j,k\ge0).
\]
Hence
\[
  \frac{|\partial_u^j\partial_v^k L(p)|}{2^{j+k}j!k!}
  \le A\left(\frac{\|u\|}{R}\right)^j\left(\frac{\|v\|}{R}\right)^k.
\]
By the binomial theorem and absolute convergence, we have
\[
  L((x+y)/2)
  =\sum_{n=0}^\infty\frac{(\partial_u+\partial_v)^n L(p)}{2^n n!}
  =\sum_{j,k\ge0}\frac{\partial_u^j\partial_v^k L(p)}{2^{j+k}j!k!}.
\]
For \(x_1,\ldots,x_n\in U_p,\ a_1,\ldots,a_n\in\R\), define \(P_m\) by
\[
  P_m(\xi):=\sum_{i=1}^n a_i\sum_{j=0}^m\frac{\langle x_i-p,\xi\rangle^j}{2^j j!}.
\]
By absolute convergence and \(\mathcal B_p\succeq0\), we have
\[
  \sum_{i,l=1}^n a_i a_l L((x_i+x_l)/2)
  =\lim_{m\to\infty}\mathcal B_p(P_m,P_m)\ge0.
\]
By \cref{fact:qvf-glockner}, we can choose a positive measure \(\mu_p\) on \(\R^d\) satisfying \(L_{\mu_p}\vert_{U_p}=L\vert_{U_p}\).
For \(p,q\in D,\ U_p\cap U_q\ne\varnothing\), applying \cref{fact:qvf-glockner} to \(U_p\cap U_q\), we have \(\mu_p=\mu_q\).
Since \(D\) is connected, we have
\[
  \exists\mu,\quad L=L_\mu\vert_D,\qquad f=\log L_\mu\vert_D\in\log\mathcal L(D).\qedhere
\]
\end{proof}

\noindent\begin{minipage}{\linewidth}
\section{Log-partition functions and their Legendre transforms for each type}
\label{sec:qvf-potentials}

For each type, Table~\ref{tab:qvf-potentials} lists the log-partition function \(k_\mu\) of the standard base measure and its Legendre transform \(k_\mu^\vee\), as computed in Sections~\ref{sec:qvf-pg-m-h}--\ref{sec:qvf-nm-k-equals-d}.

\begingroup
\setlength{\arraycolsep}{3pt}
\setlength{\jot}{2pt}
\newcommand{\qvfcoords}[1]{\qvfcell{\begin{gathered}#1\end{gathered}}}
\[
\begin{array}{@{}c|l|c|l@{}}
  \multicolumn{4}{c}{\shortstack[c]{%
    \qvftableheading{tab:qvf-potentials}{Log-partition functions and their Legendre transforms by type}\\[5pt]
    For \(f_\alpha,f_\alpha^\vee\) (\(\alpha=\mathsf N,\mathsf P,\mathsf G,\mathsf H\)), see \cref{set:qvf-basic-convex-functions}. For \(q\), see \cref{note:qvf-coordinate-exponentials}.\\[3pt]
    We give \(k_\mu\) and \(k_\mu^\vee\) modulo \(\operatorname{Aff}(\Theta_\mu)\) and \(\operatorname{Aff}(M_{F(\mu)})\), respectively.\\[2pt]
    Empty sums are taken to be \(0\).}}\\[6pt]
  \Theta_\mu & k_\mu\pmod{\operatorname{Aff}} & M_{F(\mu)} & k_\mu^\vee\pmod{\operatorname{Aff}} \\[3pt] \hline
  \multicolumn{4}{l}{\rule{0pt}{1.5em}(PG)_k\;(0\le k\le d)\enspace\text{(\cref{lem:qvf-pg-quantities})}}\\[5pt]
  \hline
  \qvfcoords{(\theta,z)\\ \theta\in\R^k\\ z\in\R^{d-k}}
    & q(\theta)+\tfrac12\|z\|^2
    & \qvfcoords{(m,y)\\ m\in(\R_{>0})^k\\ y\in\R^{d-k}}
    & \sum_i f_{\mathsf P}^\vee(m_i)+\tfrac12\|y\|^2 \\ \hline
  \multicolumn{4}{l}{\rule{0pt}{1.5em}M\enspace\text{(\cref{lem:qvf-m-quantities})}}\\[5pt]
  \hline
  \qvfcoords{\theta\in\R^d}
    & \log(1+q(\theta))
    & \qvfcoords{m\in(\R_{>0})^d\\ |m|<1}
    & \begin{aligned}&\textstyle\sum_i f_{\mathsf P}^\vee(m_i)\\&\quad{}+f_{\mathsf P}^\vee(1-|m|)\end{aligned} \\ \hline
  \multicolumn{4}{l}{\rule{0pt}{1.5em}H\enspace\text{(\cref{lem:qvf-h-quantities})}}\\[5pt]
  \hline
  \qvfcoords{(\theta,z)\\ \theta\in\R^{d-1}\\ |z|<\pi/2\\ q(\theta)<\cos z}
    & -\log(\cos z-q(\theta))
    & \qvfcoords{(m,y)\\ m\in(\R_{>0})^{d-1}\\ y\in\R}
    & \begin{aligned}
        &\textstyle\sum_i f_{\mathsf P}^\vee(m_i)\\&\quad{}-f_{\mathsf P}^\vee(1+|m|)\\
        &\quad{}+(1+|m|)f_{\mathsf H}^\vee\!\left(\tfrac{y}{1+|m|}\right)
      \end{aligned} \\ \hline
  \multicolumn{4}{l}{\rule{0pt}{1.5em}(NM\text{-}ga)_k\;(0\le k<d,\ n=d-k-1)\enspace\text{(\cref{lem:qvf-nm-k-less-than-d-quantities})}}\\[5pt]
  \hline
  \qvfcoords{(\theta,\sigma,\zeta)\\ \theta\in\R^k\\ \sigma\in\R\\ \zeta\in\R^n\\
      \begin{aligned}
        q(\theta)&<-\sigma\\
                 &\;{}-\tfrac12\|\zeta\|^2
      \end{aligned}}
    & \begin{aligned}
        &-\log\bigl(-\sigma-\tfrac12\|\zeta\|^2\\
        &\qquad\qquad{}-q(\theta)\bigr)
      \end{aligned}
    & \qvfcoords{(m,s,y)\\ m\in(\R_{>0})^k\\ s>0\\ y\in\R^n}
    & \begin{aligned}
        &\textstyle s\sum_i f_{\mathsf P}^\vee(m_i/s)\\
        &\qquad{}+\tfrac{\|y\|^2}{2s}+f_{\mathsf G}^\vee(s)
      \end{aligned} \\ \hline
  \multicolumn{4}{l}{\rule{0pt}{1.5em}(NM\text{-}ga)_d\enspace\text{(\cref{lem:qvf-nm-k-equals-d-quantities})}}\\[5pt]
  \hline
  \qvfcoords{\theta\in\R^d\\ q(\theta)<1}
    & -\log(1-q(\theta))
    & \qvfcoords{m\in(\R_{>0})^d}
    & \begin{aligned}&\textstyle\sum_i f_{\mathsf P}^\vee(m_i)\\&\quad{}-f_{\mathsf P}^\vee(1+|m|)\end{aligned} \\ \hline\omit
\end{array}
\]
\endgroup
\end{minipage}

\clearpage
\noindent\textbf{Acknowledgements.}
The author is grateful to his advisor, Taro Yoshino, for carefully reading the manuscript and for helpful suggestions on the exposition.

\medskip
\noindent\textbf{Use of generative AI.}
The author used OpenAI's ChatGPT and Codex to explore proof strategies, search the literature, check intermediate arguments, and revise the manuscript.
The author takes full responsibility for the results and proofs presented in this paper.

\end{document}